\documentclass{amsart}
\usepackage{amsmath,amscd,xypic,amssymb,combelow,color,enumitem,graphicx,float,comment,tikz,listings,array,caption,enumitem,standalone}

\usetikzlibrary{calc,positioning,shapes.geometric}

\tikzset{
  dnode/.style={circle, draw, fill=white, inner sep=0pt, minimum size=6pt},
  chain/.style={dotted, thick}
}
\definecolor{maroon}{rgb}{0.5, 0.0, 0.0}
\newcommand{\dbondR}[2]{%
  \draw[double distance=2pt] (#1) -- (#2);
  \coordinate (m) at ($(#1)!0.5!(#2)$);
  \draw ($(m)+(-2.5pt,4.5pt)$) -- ($(m)+(2.5pt,0)$) -- ($(m)+(-2.5pt,-4.5pt)$);
}
\newcommand{\dbondL}[2]{%
  \draw[double distance=2pt] (#1) -- (#2);
  \coordinate (m) at ($(#1)!0.5!(#2)$);
  \draw ($(m)+(2.5pt,4.5pt)$) -- ($(m)+(-2.5pt,0)$) -- ($(m)+(2.5pt,-4.5pt)$);
}

\tikzset{
  v/.style={draw, ellipse, minimum height=0.9cm, minimum width=1.1cm, inner sep=2pt},
  big/.style={draw, ellipse, minimum height=0.9cm, minimum width=2cm, inner sep=2pt},
}

\usepackage[T1]{fontenc}
\makeatletter
\def\squiggly{\bgroup \markoverwith{\textcolor{black}{\lower3.5\p@\hbox{\sixly \char58}}}\ULon}

\usepackage{xr-hyper}
\usepackage[
pdftex,
bookmarks=false,
colorlinks=true,
debug=true,
pdfnewwindow=true]{hyperref}

\definecolor{codegreen}{rgb}{0,0.6,0}
\definecolor{codegray}{rgb}{0.5,0.5,0.5}
\definecolor{codepurple}{rgb}{0.58,0,0.82}
\definecolor{backcolour}{rgb}{0.95,0.95,0.92}

\lstdefinestyle{mystyle}{
  backgroundcolor=\color{backcolour}, commentstyle=\color{codegreen},
  keywordstyle=\color{magenta},
  numberstyle=\tiny\color{codegray},
  stringstyle=\color{codepurple},
  basicstyle=\ttfamily\footnotesize,
  breakatwhitespace=false,         
  breaklines=true,                 
  captionpos=b,                    
  keepspaces=true,                 
  numbers=left,                    
  numbersep=5pt,                  
  showspaces=false,                
  showstringspaces=false,
  showtabs=false,                  
  tabsize=2
}

\makeatletter
  \@addtoreset{equation}{section}
\makeatother

\newtheorem{theorem}[subsection]{Theorem}

\newtheorem{proposition}[subsection]{Proposition}
\newtheorem{lemma}[subsection]{Lemma}
\newtheorem{corollary}[subsection]{Corollary}

\newtheorem{definition}[subsection]{Definition}

\newtheorem{mainconjecture}{Conjecture}

\theoremstyle{remark}

\newtheorem{remark}[subsection]{Remark}

\def\fa{{\mathfrak{a}}}
\def\fg{{\mathfrak{g}}}
\def\fh{{\mathfrak{h}}}
\def\fn{{\mathfrak{n}}}

\def\BC{{\mathbb{C}}}

\def\BZ{{\mathbb{Z}}}

\def\slaws{\text{standard Lyndon words}}

\def\aslaws{\text{affine standard Lyndon words}}

\def\irrchains{\text{irreducible chains}}
\def\SL{\mathrm{SL}}

\def\rk{\mathrm{rank}}
\def\wI{\widehat{I}}
\def\wQ{\widehat{Q}}
\def\wDelta{\widehat{\Delta}}
\def\imx{\wDelta^{+,\mathrm{imx}}}
\def\sb{\mathsf{b}}
\def\spanset{\mathcal{S}}

\newcommand\iso{\,\vphantom{j^{X^2}}\smash{\overset{\sim}{\vphantom{\rule{0pt}{0.20em}}\smash{\longrightarrow}}}\,}

\DeclareMathOperator{\spn}{span}
\DeclareMathOperator{\chain}{ch}

\def\LL{{\mathrm{L}}}

\def\sb{{\mathsf{b}}}

\def\re{\mathrm{re}}
\def\im{\mathrm{im}}
\def\ext{\mathrm{ext}}
\def\var{\varepsilon}
\def\bv{\bar{v}}
\def\Atom{\mathrm{At}}
\def\fm{\mathfrak{m}}

\begin{document}

\title[Affine standard Lyndon words: classical types]
      {\Large{\textbf{Affine standard Lyndon words:\\ classical types}}}
	
\author[Corbet Elkins and Alexander Tsymbaliuk]{Corbet Elkins and Alexander Tsymbaliuk}

\address{C.E.: Purdue University, Department of Computer Science, West Lafayette, IN, USA}
\email{cdelkins@purdue.edu}

\address{A.T.: Purdue University, Department of Mathematics, West Lafayette, IN, USA}
\email{sashikts@gmail.com}

\begin{abstract}
In this short note, we establish two remaining conjectures from our previous work~\cite{ET1, ET2} for affine standard Lyndon 
words of classical type. We also relate the key polarization given by chain monotonicity type to the standard or costandard 
factorization of the first imaginary affine SL-words.
\end{abstract}

\maketitle


\section{Introduction}


\subsection{Summary}\label{ssec:summary}
\

The free Lie algebras generated by a finite set $\{e_i\}_{i\in I}$ are known to have bases parametrized by Lyndon words 
in $I$. This was generalized to finitely generated Lie algebras $\fa$ in~\cite{LR}, with the basis parametrized by 
so-called standard Lyndon words. The key application of~\cite{LR} was to the positive subalgebras $\fn^+$ of 
simple finite dimensional $\fg$. In that context, one easily derives a natural bijection (\cite{LR}) 
\begin{equation}\label{eqn:1-to-1 intro}
  \ell \colon \Delta^+ \iso \big\{ \text{standard Lyndon words} \big\}.
\end{equation}
A decade later, \cite{L} established an iterative (Leclerc) algorithm for~\eqref{eqn:1-to-1 intro}. Moreover, the induced 
lexicographical order on $\Delta^+$ is convex by~\cite{R}. The latter played the key role in~\cite{L}, where it was shown 
how to construct a basis of the positive half $U_q(\fn^+)$ of a Drinfeld--Jimbo quantum group through the word's combinatorics.

In the recent work of Avdieiev and the second-named author~\cite{AT}, the generalization to (untwisted) affine Lie algebras 
was initiated. Let $\widehat{\fg}$ be the affinization of $\fg$, whose Dynkin diagram is obtained by extending the Dynkin 
diagram of $\fg$ with a vertex~$0$. Thus, on the combinatorial side, we consider the alphabet $\wI=I\sqcup \{0\}$. 
The corresponding positive subalgebra $\widehat{\fn}^+\subset \widehat{\fg}$ still admits the root space decomposition 
$\widehat{\fn}^+=\bigoplus_{\alpha\in \wDelta^+} \widehat{\fn}^+_{\alpha}$ with $\wDelta^+=\{\mathrm{positive\ affine\ roots}\}$. 
The key difference~is~that:
\begin{equation*}
  \dim \widehat{\fn}^+_{\alpha}=1 \quad \forall\, \alpha\in \wDelta^{+,\re} \,, \qquad
  \dim \widehat{\fn}^+_{\alpha}=|I| \quad \forall\, \alpha\in \wDelta^{+,\im}.
\end{equation*}
Here, $\wDelta=\wDelta^{+,\re}\sqcup \wDelta^{+,\im}$ is the decomposition into real and imaginary affine roots, with 
$\wDelta^{+,\im}=\{k\delta | k\geq 1\}$. It is therefore natural to consider an extended set $\widehat{\Delta}^{+,\ext}$ 
of~\eqref{eq:extended-affine-roots}. Then, the degree reasoning as in~\cite{LR} provides a natural analogue 
of~\eqref{eqn:1-to-1 intro}: 
\begin{equation}\label{eqn:affine 1-to-1 intro}
  \SL \colon \wDelta^{+,\ext} \iso \big\{ \text{affine standard Lyndon words} \big\}.
\end{equation}
In~\cite{AT}, a generalized Leclerc algorithm for this bijection was established and used to compute affine SL-words for $\fg$ 
of type $A$ with any order on $\wI$. The resulting explicit formulas illustrated a stunning \emph{periodicity} for $\aslaws$ 
(expressing all via $\{\SL(\alpha)\colon |\alpha|<|\delta|\}$) as well as \emph{pre-convexity} and \emph{monotonicity}:
\begin{align}
  & \alpha<\alpha+\beta<\beta \quad \mathrm{or} \quad \beta<\alpha+\beta<\alpha
    \qquad \forall\ \alpha,\beta,\alpha+\beta\in \wDelta^{+,\re}, 
    \label{eq:pre-convex} \\
  & \alpha<\alpha+\delta<\alpha+2\delta<\cdots \quad \mathrm{or} \quad \alpha>\alpha+\delta>\alpha+2\delta>\cdots 
    \qquad \forall\ \alpha\in \wDelta^{+,\re}.
    \label{eq:monot}
\end{align}

In our first work~\cite{ET1}, we established~\eqref{eq:monot} and generalization of~\eqref{eq:pre-convex} for all types in a 
conceptual way, i.e.\ without explicit formulas for affine SL-words. One of the key insights of~\cite{ET1} was the consideration 
of the complete flags~\eqref{eq:flag}. Furthermore, we used these results to study all imaginary affine standard Lyndon words 
$\SL_i(k\delta)$, conjecturing their form in~\cite[Conjecture 6.26]{ET1}, see Conjecture~\ref{conj:imaginary}. This conjecture 
was established for $i=1$ in~\cite[Proposition 6.25]{ET1}, for exceptional types using our code and~\cite[Proposition 6.31]{ET1}, 
and for \emph{special orders} on $\wI$, i.e.\ those orders for which $\delta$ contains only one instance of the smallest 
simple root~$\alpha_\var$.

In our second work~\cite{ET2}, we reversed the logic of~\cite{AT} by using the results of~\cite{ET1} to establish the periodicity 
of chains of all real affine SL-words. The key insight for this analysis in~\cite{ET2} was the consideration of the polarization 
of the finite root system induced by the sets of increasing and decreasing chains~\eqref{eq:key-polarization}.   
For decreasing chains, the second option of~\eqref{eq:monot}, the periodicity was established in~\cite[Theorem 5.25]{ET2}, 
with tight bounds on the resulting periodicity function obtained in~\cite[Corollary 5.43, Proposition 5.48]{ET2}. For 
increasing chains, the first option of~\eqref{eq:monot}, the periodicity was established in~\cite[Theorem~6.32]{ET2}, with 
tight bounds on the resulting periodicity function obtained in \cite[Corollary~6.42, Proposition~6.43]{ET2}. However, 
our analysis of increasing chains crucially relied on~\cite[Conjecture 4.27]{ET2}, see Conjecture~\ref{conj:connectivity}. 
This conjecture was verified for exceptional types through our code and proved for \emph{special orders} on $\wI$ 
in~\cite[Lemma 4.31]{ET2}. We emphasized the importance of using the standard factorization for decreasing 
chains, costandard factorization for increasing chains, and costandard factorization to break down any 
sufficiently long real affine SL-words into simple ``building~blocks''.

In this short note we establish above conjectures in the remaining classical types $B^{(1)}_n, C^{(1)}_n, D^{(1)}_n$ 
when the smallest simple root $\alpha_\var$ appears exactly twice in $\delta$. We also explicitly describe the simple 
roots $\beta_i$ of~\cite[\S 4.1]{ET2} by identifying them with degrees of the prefix in either standard or costandard 
factorizations of $\SL_i(\delta)$.


\subsection{Outline}\label{ssec:outline}
\

\noindent
The structure of the present note is the following: 

\noindent
$\bullet$ 
In Section~\ref{sec:setup}, we recall the basic results about (affine) standard Lyndon words. 

\noindent
$\bullet$
In Section~\ref{sec:earlier-results}, we recall some of our earlier results from~\cite{ET1,ET2}, state the two 
remaining conjectures from these papers, and recall their validity for special orders.

\noindent
$\bullet$
In Section~\ref{sec:twice}, we provide an analysis for the remaining orders in classical types. 
We prove both conjectures and explicitly describe the key polarization of~\cite{ET2}.


\subsection{Acknowledgment}\label{ssec:acknowl}
\

A.T.\ is indebted to the MPIM Bonn where key ideas for this project were developed in July 2026; to Y.~Avdieiev for 
collaboration on~\cite{AT} and discussion of $C$-type affine SL-words that motivated this note. A.T.\ acknowledges 
support by NSF Grant DMS-2302661 and is very grateful to the Simons Fellowship MPS-SFM-00020373 for the unique 
opportunity to focus on research during a year-long sabbatical.


\section{Preliminaries}\label{sec:setup}

In this section, we recall basics of standard Lyndon words following~\cite{LR,L,AT}.


\subsection{Lyndon and standard Lyndon words}\label{ssec:SL-words}
\

Let $I$ be a finite ordered alphabet, and let $I^*$ be the set of all finite length words in the alphabet $I$, 
endowed with the lexicographic order. For $u = [i_1\ldots i_k] \in I^*$, we set $|u| = k$. 
For a word $w = [i_1 \dots i_k]\in I^*$, the subwords:
\begin{equation*}
  w_{a|} =  [i_1 \dots i_a] \qquad \text{and} \qquad w_{|a} = [i_{k-a+1} \dots i_k]
\end{equation*}
with $0\leq a\leq k$ are usually called a \emph{prefix} and a \emph{suffix} of $w$, respectively. 
We call such a prefix or a suffix proper if $0<a<k$. A word $w$ is called \textbf{Lyndon} if 
\[ 
  w < w_{| a} \qquad \forall\, 0 < a < |w|.
\]
Recall that if $\ell_1 < \ell_2$ are Lyndon, then $\ell_1\ell_2$ is also Lyndon.

Let us now recall several basic facts from the theory of Lyndon words (cf.~\cite{Lo}):

\begin{proposition}
(a) Any word $w\in I^*$ has a unique  \textbf{canonical factorization}:
\begin{equation*}
  w = \ell_1 \dots \ell_k  \quad \text{with} \quad \ell_1 \geq \dots \geq \ell_k \in \LL.
\end{equation*}

\noindent
(b) Any Lyndon word $\ell$ with $|\ell|>1$ has a \textbf{costandard factorization} $\ell = \ell^l \ell^r$ 
defined by the property that $\ell^r$ is the longest proper suffix of $\ell$ which is also a Lyndon word. 
Then, $\ell^l$ is also a Lyndon word. 

\smallskip
\noindent
(c) Any Lyndon word $\ell$ with $|\ell|>1$ has a \textbf{standard factorization} $\ell = \ell^{ls} \ell^{rs}$ 
defined by the property that $\ell^{ls}$ is the longest proper prefix of $\ell$ which is also a Lyndon word. 
Then, $\ell^{rs}$ is also a Lyndon word.
\end{proposition}

Let $\fa$ be a Lie algebra generated by a finite set $\{e_i\}_{i \in I}$ labeled by the alphabet~$I$. 
The \textbf{bracketing} of $\ell\in \LL$ is given inductively by $\sb[\ell] = [\sb[\ell^l],\sb[\ell^r]] \in \fa$ 
if $|\ell|>1$ and $\sb[i] = e_i \in \fa$ for $i \in I$. The major importance of this definition is as follows:

\begin{theorem}\label{thm:Lyndon.theorem}(\cite[Theorem 5.3.1]{Lo})
If $\fa$ is a free Lie algebra in the generators $\{e_i\}_{i\in I}$, then the set
$\big\{\sb[\ell] \,|\, \ell\in \LL \big\}$ provides a basis of $\fa$.
\end{theorem}

A generalization of Theorem~\ref{thm:Lyndon.theorem} to Lie algebras $\fa$ generated by $\{e_i\}_{i\in I}$ 
was provided in~\cite{LR}. To state the result, define ${_we}\in U(\fa)$ for any word $w\in I^*$:
\begin{equation*}
  _{[i_1 \dots i_k]}e = e_{i_1} \dots e_{i_k} \in U(\fa).
\end{equation*}
Consider the new order on $I^*$: $v\succeq w$ iff $|v|<|w|$ or $|v|=|w|, v \geq w$. A word $w$ is called \textbf{standard} 
if $_we\in U(\fa)$ cannot be expressed as a linear combination of $_ve$ for various $v \succ w$, and likewise a Lyndon word 
$\ell$ is called \textbf{standard Lyndon} if $\sb[\ell]\in \fa$ cannot be expressed as a linear combination of $\sb[v]$ 
for various Lyndon words $v \succ \ell$. According to~\cite[(2.8)]{LR}, this terminology is compatible: a Lyndon word is 
standard iff it is standard Lyndon. Let $\SL$ be the set of all standard Lyndon words. The major importance of this 
definition is due to the following result:

\begin{theorem}\label{thm:standard Lyndon theorem}(\cite[Theorem 2.1]{LR})
For any Lie algebra $\fa$ generated by a finite collection $\{e_i\}_{i\in I}$, the set
$\big\{\sb[\ell] \,|\, \ell\in \SL \big\}$ provides a basis of $\fa$.
\end{theorem}

The key application of this result in~\cite{LR} was to the positive subalgebra $\fn^+$ of a simple Lie algebra $\fg$,  
generated by $\{e_i\}_{i\in I}$ subject to Serre relations for $i\ne j\in I$. Endowing $I$ with any order allows to 
introduce Lyndon and standard Lyndon words. In particular, one of the key results of~\cite[\S3]{LR} for this setup  
was the bijection:
\begin{equation}\label{eqn:associated word}
  \ell \colon \Delta^+ \,\iso\, \big\{\slaws \big\} 
  \quad \mathrm{with} \quad \deg \ell(\alpha) = \alpha,
\end{equation}
where $\Delta^+$ is the set of positive roots of $\fg$. This bijection is described explicitly via
\begin{equation}\label{eqn:Leclerc-finite}
  \ell(\alpha)=\max \big\{\ell(\gamma_1)\ell(\gamma_2) \,|\, 
    \gamma_1,\gamma_2\in \Delta^+, \alpha=\gamma_1+\gamma_2, \ell(\gamma_1)<\ell(\gamma_2)\big\},
\end{equation}
due to~\cite[Proposition 25]{L}, providing an efficient algorithm to compute all $\ell(\alpha)$ by induction 
on the height $|\alpha|$. Notably, the induced order on $\Delta^+$ is convex by~\cite{R}:
\begin{equation*}
  \ell(\gamma_1)<\ell(\gamma_1+\gamma_2)<\ell(\gamma_2) 
  \qquad \mathrm{if} \qquad \ell(\gamma_1)<\ell(\gamma_2) \ \ \mathrm{and} \ \ \gamma_1+\gamma_2\in \Delta^+.  
\end{equation*}

\begin{remark}\label{rem:bracketing-indep-finite}
Using the following basic property of root spaces for simple $\fg$: 
 $$[\fg_{\gamma_1},\fg_{\gamma_2}]=\fg_{\gamma_1+\gamma_2} \qquad \forall\, \gamma_1, \gamma_2, \gamma_1+\gamma_2\in \Delta^+,$$ 
we note that one gets the same standard Lyndon words if rather using the standard factorization instead of the 
costandard one in the definition of the bracketing $\sb[-]$.
\end{remark}


\subsection{Affine analogues}\label{ssec:affine-SL}
\

Generalization of the above results to affine Lie algebras was initiated in~\cite{AT} and continued in~\cite{ET1,ET2}. 
Explicitly, we are interested in the theory of standard Lyndon words for the positive subalgebra $\widehat{\fn}^+$ of 
the untwisted affine Lie algebra $\widehat{\fg}$, generated by $\{e_i\}_{i\in \wI}$ subject to the Serre relations 
for $i\ne j\in \wI$. Endowing $\wI$ with any order allows us to introduce Lyndon and standard Lyndon words. 
Henceforth, we shall often use the term \textbf{affine standard Lyndon (SL) words} in such setup.

Let $\fg$ be a simple finite dimensional Lie algebra with simple roots $\{\alpha_i\}_{i\in I}\subset \Delta^+$. 
The corresponding affine root lattice $\wQ=Q \times \BZ$ is generated by $\{(\alpha_i,0)\}_{i\in I}$ and 
$\alpha_0:=(-\theta,1)$, where $\theta\in \Delta^+$ is the highest root. Set $\wI := I \sqcup \{0\}$ and endow $\wQ$ 
with the pairing $((\alpha,n),(\beta,m))=(\alpha,\beta)$ for all $\alpha,\beta\in Q$ and $n,m \in \BZ$. This gives rise 
to the \textbf{affine Lie algebra} $\widehat{\fg}$, generated by $\{e_i,f_i,h_i\}_{i\in \wI}$ subject to Chevalley--Serre 
defining relations determined by the affine Cartan matrix 
$\big(a_{ij}=\frac{2(\alpha_i,\alpha_j)}{(\alpha_i,\alpha_i)}\big)_{i,j\in \wI}$. 
The associated affine root system $\wDelta=\wDelta^+ \sqcup \wDelta^-$ has the following explicit description:
\begin{equation}\label{eq:affine-roots}
  \wDelta^+ =  \big\{ \Delta^+ \times \BZ_{\geq 0} \big\} 
    \sqcup \big\{ 0 \times \BZ_{>0} \big\} \sqcup \big\{ \Delta^- \times \BZ_{>0} \big\}.
\end{equation}
Here, $\delta=\alpha_0+\theta=(0,1) \in Q \times \BZ$ is the \emph{null root} of the affine root system $\wDelta$. 
We have the \emph{root space} decomposition 
$\widehat{\fg}=\widehat{\fh} \oplus \bigoplus_{\alpha \in \wDelta} \widehat{\fg}_{\alpha}$, 
with $\widehat{\fh}$--Cartan subalgebra.

Let us now recall another realization of $\widehat{\fg}$. To this end, consider the Lie algebra
\begin{equation*}
\begin{split}
  & \widetilde{\fg}=\fg\otimes \BC[t,t^{-1}]\oplus \BC\cdot \mathsf{c}
    \quad \mathrm{with\ a\ Lie\ bracket\ given\ by}\\
  & [x\otimes t^k,y\otimes t^m]=[x,y]\otimes t^{k+m}+k\delta_{k,-m}(x,y)\cdot \mathsf{c}
    \quad \mathrm{and} \quad [\mathsf{c},x\otimes t^k]=0,
\end{split}
\end{equation*}
for all $x,y\in \fg$, $k,m\in \BZ$, where $(\cdot,\cdot)\colon \fg\times\fg\to \BC$--nondegenerate invariant pairing.
The assignment $e_i \mapsto e_i \otimes t^0, f_i \mapsto f_i \otimes t^0\ (i\in I)$, 
$e_0 \mapsto e_{-\theta} \otimes t^1, f_0 \mapsto e_\theta \otimes t^{-1}$ gives rise to a Lie algebra isomorphism 
$\widehat{\fg}\ \iso\ \widetilde{\fg}$. Thus, the root subspaces in~\eqref{eq:affine-roots} are:
\begin{align*}
  \widehat{\fg}_{(\alpha,k)} &= \fg_\alpha\otimes t^k \quad \ \mathrm{for}\ 
    (\alpha,k)\in \wDelta^{+,\re}:=\big\{\Delta^+ \times \BZ_{\geq 0} \big\} \sqcup \big\{ \Delta^- \times \BZ_{>0} \big\},\\
  \widehat{\fg}_{k\delta} &= \fh \otimes t^k \qquad \mathrm{for} \
    k\delta\in \wDelta^{+,\im}:=\big\{ 0 \times \BZ_{>0} \big\},
\end{align*}
with a standard \emph{root space} decomposition $\fg=\fh\oplus \bigoplus_{\alpha\in \Delta} \fg_\alpha$, $\fh$--Cartan subalgebra. 
As $\dim(\fg_\alpha)=1$ for all $\alpha\in \Delta$ while $\dim(\fh)=\rk(\fg)=|I|$, we therefore get 
\begin{equation*}
  \dim(\widehat{\fg}_\alpha)=1 \quad \forall\ \alpha\in \wDelta^{+,\re} \,, \qquad
  \dim(\widehat{\fg}_\alpha)=|I| \quad \forall\ \alpha\in \wDelta^{+,\im}.
\end{equation*}
Let $\widehat{\fn}^+$ be the Lie subalgebra of $\widehat{\fg}$ generated by $\{e_i\}_{i\in \wI}$, so that 
$\widehat{\fn}^+=\oplus_{\alpha\in \wDelta^+} \widehat{\fg}_\alpha$. 
The key difference with the above case of finite $\fn$ is that imaginary root subspaces are higher dimensional, in particular, 
we no longer have a bijection~\eqref{eqn:associated word}. However, a degree reasoning similar to that of~\cite[\S3]{LR} 
still implies that there is a unique (real) affine SL-word $\SL(\alpha)$ for every real root $\alpha\in \wDelta^{+,\re}$ and 
$|I|$ (imaginary) affine SL-words $\SL_1(\alpha)>\dots>\SL_{|I|}(\alpha)$ for all imaginary $\alpha=k\delta\in \wDelta^{+,\im}$.

Following~\cite[(5.1)]{AT}, let us consider the following upgrade of~\eqref{eq:affine-roots}:
\begin{equation}\label{eq:extended-affine-roots}
  \wDelta^{+,\ext} := \wDelta^{+,\re} \cup \imx  \quad \mathrm{with} \quad 
  \imx:=\big\{(k\delta,r) \,|\, k \geq 1, 1 \leq r \leq |I| \big\}, 
\end{equation}
counting imaginary roots with multiplicities. For convenience, for any $\alpha \in \wDelta^{+,\re}$, $\beta = (k\delta,i)$, 
we set $\alpha + \beta = \beta+\alpha = \alpha + k\delta$. We can thus naturally generalize~\eqref{eqn:associated word}:
\begin{equation}\label{eqn:associated word affine}
  \SL \colon \wDelta^{+,\ext} \,\iso\, \big\{ \aslaws \big\},  \quad \SL((k\delta,r)) := \SL_r(k\delta). 
\end{equation}
This bijection can be iteratively computed akin to~\eqref{eqn:Leclerc-finite} via~\cite[Proposition~3.4]{AT}:

\begin{proposition}\label{prop:generalized.Leclerc.algo}
The affine standard Lyndon words (with respect to $\widehat{\fn}^+$) are determined inductively by the following 
\textbf{(generalized) Leclerc algorithm}:

\smallskip
\noindent
(a) For simple roots, we have $\SL(\alpha_i)=[i]$. For other real $\alpha\in \wDelta^{+,\re}$, we have:
\begin{equation}\label{eq:generalized Leclerc}
  \SL(\alpha) =
  \max\left\{\SL(\gamma_1)\SL(\gamma_2) \,\Big|\,
   \substack{\alpha=\gamma_1+\gamma_2,\, \gamma_1,\gamma_2\in \wDelta^{+,\ext}\\ \SL(\gamma_1)<\SL(\gamma_2)\\
             [\sb[\SL(\gamma_1)],\sb[\SL(\gamma_2)]]\neq 0} \right\}.
\end{equation}

\noindent
(b) For imaginary $\alpha\in \wDelta^{+,\im}$, the corresponding $|I|$ $\aslaws$ $\{\SL_k(\alpha)\}_{k=1}^{|I|}$ are 
the $|I|$ lexicographically largest words from the list as in the right-hand side of~\eqref{eq:generalized Leclerc}
whose bracketings are linearly independent.
\end{proposition}

The bijection~\eqref{eqn:associated word affine} induces a \emph{lexicographical order} on $\wDelta^{+,\ext}$ via
\begin{equation}\label{eq:order.ext}
    \alpha < \beta \Longleftrightarrow \SL(\alpha) < \SL(\beta) \qquad \forall\, \alpha,\beta \in \wDelta^{+,\ext}.
\end{equation}


\section{Some earlier results}\label{sec:earlier-results}

In this section, we recall some key results from~\cite{ET1,ET2} that are relevant to this note 
(we omit the proofs, referring the interested reader to \emph{loc.\ cit.} for details).


\subsection{Flags, convexity, monotonicity, and Conjecture 1}
\

As emphasized in~\cite{ET1,ET2}, it is important to consider both standard and costandard factorizations of 
affine standard Lyndon words. To this end, we recall the following structural result on standard factorizations 
from~\cite[Lemma~14]{L}:

\begin{lemma}\label{lemma:leclerc.14}  
Any Lyndon word $\ell$ can be written as 
\begin{equation*}
  \ell = (\ell^{ls})^{k+1}fx, 
\end{equation*}
where $k\geq 0$, $f$ is a possibly empty proper prefix of $\ell^{ls}$, and $x$ is a single letter. 
\end{lemma}

One of main ideas from~\cite{ET1} was the consideration of the complete flags 
\begin{equation}\label{eq:flag}
\begin{split}
  & 0=\spanset_0^k \subset \spanset_1^k \subset \cdots \subset\spanset_{|I|}^k = \widehat{\fg}_{k\delta}=\fh t^k 
     \qquad \forall\, k\in \BZ_{>0}, \\
  & \mathrm{with}\quad  \spanset_i^k := \spn\big\{ \sb[\SL_1(k\delta)], \dots,\sb[\SL_i(k\delta)] \big\}. 
\end{split}
\end{equation}
This provides a proper invariant for bracketing, due to~\cite[Proposition 4.18]{ET1}:

\begin{proposition}\label{prop:general.bracketing}
For any factorization $u = u_1u_2$ with $u,u_1,u_2 \in \SL$, we have:

\smallskip
\noindent
(a) $[\sb[u_1],\sb[u_2]] \neq 0$;

\smallskip
\noindent
(b) if $u$ is imaginary and $u = \SL_i(k\delta)$, then $[\sb[u_1],\sb[u_2]] \in \spanset^{k}_i \backslash\spanset_{i-1}^k$.
\end{proposition}

In particular, if we used the standard factorization instead of the costandard one in the definition of $\sb[-]$, we 
would still get exactly the same affine standard Lyndon words and the same flags $\spanset_\bullet^k$ from~\eqref{eq:flag} 
by~\cite[Remark 4.19]{ET1}, cf.~Remark~\ref{rem:bracketing-indep-finite}. Moreover, the construction~\eqref{eq:flag} 
also associates important imaginary words to each real root $\alpha \in \wDelta^{+,\re}$ and $k\in \BZ_{>0}$ 
(cf.~\cite[Definition 4.14, Lemmas~4.15,~4.17]{ET1}):

\begin{definition}\label{def:mk}
For any $\alpha \in \wDelta^{+,\re}$ and $k\in \BZ_{>0}$, we define: 
\begin{align*}
  m_k(\alpha) &= (k\delta,i)\quad \mathrm{with} \quad  h_\alpha t^k \in \spanset_{i}^k \backslash\spanset_{i-1}^k, \\ 
  M_k(\alpha) &= \max \big\{\beta \in \imx \colon |\beta| = |k\delta|,\, [\sb[\SL(\beta)],\sb[\SL(\alpha)]] \neq 0 \big\}.
\end{align*}
\end{definition}

The dependence of above constructions on the parameter $k$ is actually inessential as follows 
from~\cite[Proposition 6.2, Corollary 6.4]{ET1}, which are summarized below:

\begin{proposition}\label{prop:spanset.equiv}
(a) For any $i \in \{0,1,\ldots,|I|\}$ and $k \in \BZ_{>0}$, we have $\spanset_{i}^{k+1} = \spanset_i^kt$.

\smallskip
\noindent
(b) For any $k,p \in \BZ_{>0}$ and $\alpha \in \wDelta^{+,\re}$, we have:
\begin{align*}
  M_k(\alpha) = (k\delta,i) &\iff M_p(\alpha) = (p\delta,i), \qquad\\
  m_k(\alpha) = (k\delta,j) &\iff m_p(\alpha) = (p\delta,j).
\end{align*}
\end{proposition}

We also record the following basic properties (\cite[Corollaries~4.22,~4.23,~6.9]{ET1}):

\begin{corollary}\label{cor:mk.im.factor}
(a) For any $1\leq i\leq |I|$, $k\in \BZ_{>0}$, and any splitting $\SL_i(k\delta) = uv$ with $u,v \in \SL$, 
we have $m_k(\deg(u)) = (k\delta,i)=m_k(\deg(v))$.

\smallskip
\noindent
(b) Let $\SL(\alpha) = uv$ with $u,v \in \SL$ and $\alpha \in \wDelta^{+,\re}$. If $u$ is imaginary, then 
$u = \SL(M_1(\alpha))$, while if $v$ is imaginary, then $v = \SL(M_1(\alpha))$.
\end{corollary}

However, the major role of functions $m_k,M_k$ is played by the generalization of the pre-convexity~\eqref{eq:pre-convex} 
and monotonicity~\eqref{eq:monot}, constituting the main results~of~\cite{ET1}. To state the latter, we recall that 
for any $\alpha\in \wDelta^{+,\re}$ the \textbf{chain} of $\alpha$ is defined as
\begin{equation*}
  \chain(\alpha) = (\alpha', \alpha'+\delta, \alpha'+2\delta, \alpha'+3\delta, \ldots),
\end{equation*}
where $\alpha=\alpha'+k\delta$ with $\alpha'\in \wDelta^{+,\re}, |\alpha'|<|\delta|, k\in \BZ_{\geq 0}$, that is, 
$\alpha'\in \Delta^+\cup (\delta-\Delta^+)$.

\begin{theorem}[Convexity]\cite[Theorem 5.4, Remark 5.8]{ET1}\label{thm:convexity}
Order~\eqref{eq:order.ext} satisfies: 
\begin{enumerate}[leftmargin=0.7cm]
    
\item[$\bullet$]  
If $\alpha < \beta$ with $\alpha,\beta,\alpha + \beta \in \wDelta^{+,\re}$, then $\alpha < \alpha + \beta < \beta$;
    
\item[$\bullet$]         
If $\alpha < m_k(\alpha)$ with $\alpha \in \wDelta^{+,\re}$ and $k>0$, then $\alpha < \alpha + k\delta < m_k(\alpha)$;
    
\item[$\bullet$] 
If $M_k(\beta) < \beta$ with $\beta \in \wDelta^{+,\re}$ and $k>0$, then $M_k(\beta) < \beta + k\delta < \beta$;
    
\item[$\bullet$] 
If $\alpha < \beta$ with $\alpha,\beta \in \wDelta^{+,\re}$ and $\alpha + \beta = k\delta$, then: 

\center{$\alpha < m_k(\alpha) = m_k(\beta) \leq M_k(\alpha) = M_k(\beta) < \beta$.}    
\end{enumerate}
\end{theorem}

\begin{proposition}[Monotonicity]\cite[Proposition 5.21]{ET1}\label{prop:monotonicity}
For $\alpha \in \wDelta^{+,\re}$, the chain chain $\chain(\alpha)$ is monotonous. 
Moreover, the following are equivalent:
\begin{enumerate}[leftmargin=0.7cm]

\item[$\bullet$] 
$\chain(\alpha)$ is monotone increasing (resp.\ decreasing);

\item[$\bullet$]  
$\alpha < M_1(\alpha)$ (resp.\ $\alpha > M_1(\alpha))$;

\item[$\bullet$]  
$\alpha < m_k(\alpha)$ for all $k$ (resp.\ $\alpha > M_k(\alpha)$ for all $k$).

\end{enumerate}
\end{proposition}

Let $\mathcal{I}$ and $\mathcal{D}$ denote the sets of increasing and decreasing chains, respectively. 
As an important application of above two theorems, we note the following duality: 
\begin{equation}\label{eq:monot-duality}
  \chain(\alpha')\in \mathcal{I} \iff  \chain(\delta - \alpha')\in \mathcal{D}.
\end{equation}
The next simple property is due to~\cite[Lemma~5.25]{ET1}:

\begin{lemma}\label{lem:monotonicity-additive}
If $\alpha,\beta, \alpha + \beta \in \wDelta^{+,\re}$, and both chains $\chain(\alpha),\chain(\beta)$ are increasing 
(resp.\ decreasing), then the chain $\chain(\alpha + \beta)$ is also increasing (resp.\ decreasing).
\end{lemma}

Let us recall some basic properties of imaginary SL-words established in~\cite[\S6]{ET1} through the 
convexity and monotonicity (\cite[Lemmas~5.27,~6.7,~6.8,~6.18]{ET1}):

\begin{lemma}\label{lem:imaginary-properties}
(a) For any $i \in \{1,2,\ldots,|I|\}$, we have $\SL_i(\delta) > \SL_i(2\delta) > \dots$.

\smallskip
\noindent
(b) For any $i \in \{1,2,\ldots,|I|-1\}$ and $k \in \BZ_{>0}$, we have $\SL_{i+1}(k\delta) < \SL^{ls}_i(k\delta)$.

\smallskip
\noindent
(c) For any $i \in \{1,2,\ldots,|I|\}$ and $k \in \BZ_{>0}$, we have $|\deg(\SL^{ls}_i(k\delta))| > |(k-1)\delta|$.

\smallskip
\noindent
(d) For any $i \in \{1,2,\ldots,|I|\}$ and $k \in \BZ_{>0}$, $\SL^{ls}_i(k\delta)$ is a prefix of $\SL^{ls}_{i}((k+1)\delta)$.  
\end{lemma}

The structure of imaginary affine SL-words for any order in any affine type turned out to be more compelling than for affine 
$A$-type as studied in~\cite{AT}. Using thorough computer checks, the following form was conjectured in~\cite[Conjecture~6.26]{ET1}:

\begin{mainconjecture}\label{conj:imaginary}
For all $i \in \{1,2,\ldots,|I|\}$ and $k \in \BZ_{>0}$, we have:
\begin{equation}\label{eq:conf_formula}
  \SL_i(k\delta) = \SL^{ls}_i(\delta)\underbrace{w'}_{k-1 \text{ times}} \SL_i^{rs}(\delta), \qquad 
  \SL^{ls}_i(k\delta) = \SL^{ls}_i(\delta)\underbrace{w'}_{k-1 \text{ times}},
\end{equation}
where $w'$ is a cyclic permutation of some $\SL_j(\delta)$ for $j \leq i$. 
\end{mainconjecture}

According to~\cite[Proposition 6.31]{ET1}, it suffices to verify~\eqref{eq:conf_formula} for $k=2$, while the above structure 
of $w'$ is also implied by~\eqref{eq:conf_formula} due to~\cite[Remark~6.28]{ET1}. Using this, we were able to check the above 
conjecture for all orders in all exceptional types (using our Python code), and prove it for $i=1$ in~\cite[Proposition 6.25]{ET1}, 
whereas $w'=\SL_1(\delta)$. Finally, we verified the validity of Conjecture~\ref{conj:imaginary} for the case of special orders, 
whereas $w'=\SL(M_1(\deg(\SL^{ls}_i(\delta))))$, see Section~\ref{ssec:once} below. 
We shall establish Conjecture~\ref{conj:imaginary} for the remaining orders in classical types in Section~\ref{ssec:Conj1-proof}.


\subsection{Polarization, periodicity, and Conjecture 2}\label{ssec:ET2-results}
\

The chain periodicities of~\cite{ET2}, generalizing the $A$-type patterns of~\cite{AT}, 
were crucially based on the following observation (\cite[Lemma 4.5, Proposition 4.10]{ET2}):

\begin{proposition}\label{prop:irr.chains}
(a) Let $\Delta^+_p=\{\alpha' \colon \chain(\alpha')\in \mathcal{I}\}$ and 
$\Delta^-_p=\{\alpha' \colon \chain(\alpha')\in \mathcal{D}\}$, with $\alpha'\in \wDelta^{+,\re}$, $|\alpha'|<|\delta|$. 
This gives rise to a polarization of the finite root system:
\begin{equation}\label{eq:key-polarization}
  \Delta=\Delta^+_p\cup \Delta^-_p.
\end{equation}

\noindent
(b) There are increasing \irrchains\ $\{\chain(\beta_i)\}_{i=1}^{|I|}$ with $|\beta_i|<|\delta|$ such that 
$m_1(\beta_i) = (\delta,i)$ and any element of $\mathcal{I}$ can be uniquely expressed as a sum of those. 
\end{proposition}

We also recall some basic properties of~\cite[Corollaries 4.22--4.24]{ET2}:

\begin{corollary}\label{cor:pref-suff}
(a) For any $\alpha,\beta,\alpha + \beta \in \wDelta^{+,\re}$ with $\alpha < \beta$, we have:
$$ 
  \chain(\alpha + \beta) \in \mathcal{I} \Rightarrow \chain(\alpha) \in \mathcal{I}, \qquad  
  \chain(\alpha + \beta) \in \mathcal{D} \Rightarrow \chain(\beta) \in \mathcal{D}.
$$

\noindent
(b) For any $\alpha,\beta,\alpha + \beta \in \wDelta^{+,\re}$, if $\chain(\alpha) \in \mathcal{I}$ and 
$\chain(\beta) \in \mathcal{D}$, then $\alpha< \alpha +\beta < \beta$.

\smallskip
\noindent
(c) For any $\alpha \in \wDelta^{+,\re}$ and $\hat\alpha \in \chain(\alpha)$:
\begin{itemize}[leftmargin=0.7cm]

\item[$\bullet$]  
if $\chain(\alpha) \in \mathcal{I}$ and $\ell \in \LL$ is a nonempty prefix of $\SL(\hat\alpha)$, 
then $\chain(\deg(\ell)) \in \mathcal{I}$;

\item[$\bullet$] 
if $\chain(\alpha) \in \mathcal{D}$ and $\ell \in \LL$ is a nonempty suffix of $\SL(\hat\alpha)$, 
then $\chain(\deg(\ell)) \in \mathcal{D}$.

\end{itemize}

\smallskip
\noindent
(d) For any $\alpha \in \imx$:
\begin{itemize}[leftmargin=0.7cm]

\item[$\bullet$] 
if $\ell \in \LL$ is a nonempty proper prefix of $\SL(\alpha)$, then $\chain(\deg(\ell)) \in \mathcal{I}$;

\item[$\bullet$] 
if $\ell \in \LL$ is a nonempty proper suffix of $\SL(\alpha)$, then $\chain(\deg(\ell)) \in \mathcal{D}$.

\end{itemize}
\end{corollary}

The periodicity of increasing chains from~\cite[Theorem 6.32]{ET2} crucially relied on a ``Connectivity'' conjecture 
recalled below. Consider the nested root subsystems 
  $$ \Delta_i =\{\alpha \in \Delta \colon h_\alpha t \in \spanset_i^1\} \subset \Delta \qquad \forall\, 1\leq i\leq |I|$$ 
induced by $\spanset_\bullet^1$ of~\eqref{eq:flag}. Each $\Delta_i$ is naturally equipped with a polarization 
through \eqref{eq:key-polarization} with positive simple roots $\{\beta_j\}_{j=1}^i$. The following is~\cite[Conjecture~4.27]{ET2}:

\begin{mainconjecture}[Connectivity]\label{conj:connectivity}
For any $1\leq i\leq |I|$, the root subsystem $\Delta_i$ is irreducible, or equivalently, 
the Dynkin subdiagram formed by $\{\beta_j\}_{j=1}^{i}$ is connected. 
\end{mainconjecture}

According to~\cite[Proposition 4.28]{ET1} (crucially based on the classical connectedness property for supports 
of roots in $\Delta$), it suffices to verify that 
\begin{equation}\label{eq:connect-sufficient}
  \SL^{r}_i(\delta)\ne \SL^{rs}_i(\delta) \qquad \forall\, i>1. 
\end{equation}  
Using this, we were able to check the above conjecture for all orders in all exceptional types (through our Python code), 
and also prove it for the case of special orders. We shall establish Conjecture~\ref{conj:connectivity} for the remaining 
orders in classical types in Section~\ref{ssec:Conj2-proof}.

\begin{remark}\label{rem:SL1}
In contrast to~\eqref{eq:connect-sufficient}, we note that combining Corollary~\ref{cor:mk.im.factor}(a) with 
$\dim(\spanset_1^1) = 1$, we always have the equality $\SL^{r}_1(\delta)=\SL^{rs}_1(\delta)$.
\end{remark}

The key application of Conjecture~\ref{conj:connectivity} was in the study of words $y_i$ entering the periodicity patterns 
of all increasing chains. 
Specifically, according to~\cite[Theorem 6.32]{ET2} any sufficiently long increasing SL-word is a concatenation of 
``building blocks'' of the form $y_i (\SL_j(\delta))^{\#}w_\bullet$, in contrast to the case of decreasing SL-words 
being rather concatenated through $(\SL_j(\delta))^{\#}w_\bullet$ by~\cite[Theorem 5.25]{ET2}. The construction of 
$y_i$ from~\cite[Lemma 6.9, Definition 6.10]{ET2} implies the second property below, while Conjecture~\ref{conj:connectivity} 
implies the first property by~\cite[Lemma 6.11]{ET2}:

\begin{proposition}\label{prop:y-properties}
(a) If Conjecture~\ref{conj:connectivity} holds, then $\deg(y_i)\in \chain(\beta_i)$.

\smallskip
\noindent
(b) $y_i=\SL^{ls}_i(\delta) v_1\dots v_{N-1}$ with $v_1\geq \dots \geq v_{N-1}>\SL(M_1(\beta_i))$. 
\end{proposition}

Finally, the relevance of $y_i$ to imaginary SL-words is due to~\cite[Lemma 6.45]{ET2}:

\begin{lemma}\label{lem:y-vs-imaginary}
Choose the smallest $k>0$ such that $|y_i|<k|\delta|$, and let $M_1(\beta_i)=(\delta,\jmath)$. 
Then, for some (possibly empty) prefix $\tilde{w}$ of $\SL_\jmath(\delta)$, we have 
\[
  \SL^{ls}(k'\delta) = y_i (\SL_\jmath(\delta))^{k'-k}\tilde{w} = \SL^{ls}_i(\delta) v_1\dots v_{N-1} (\SL_\jmath(\delta))^{k'-k}\tilde{w} 
  \qquad \forall\, k'\geq k. 
\]    
\end{lemma}


\subsection{Special orders}\label{ssec:once}
\

Recall that an order $<$ on $\wI$ is called \textbf{special} if the smallest letter $\var\in \wI$ is such that $\alpha_\var$ 
appears exactly once in $\delta$. This includes any order in type $A^{(1)}_n$ as well as any order in any type with $0\in \wI$ 
being the smallest letter. The description of SL-words for special orders is quite simple and looks similar to affine $A$-type 
of~\cite{AT}.
The imaginary SL-words for special orders were described in~\cite[Theorem~6.14]{ET1}:
\begin{equation*}
  \SL_i(k\delta) = \SL^{ls}_{i}(\delta) \underbrace{\SL(M_1(\gamma_i))}_{k-1 \text{ times}}\SL_i^{rs}(\delta),\
  \quad \SL_i^{ls}(k\delta) = \SL^{ls}_{i}(\delta) \underbrace{\SL(M_1(\gamma_i))}_{k-1 \text{ times}},
\end{equation*}
for any $k \in \BZ_{>0}$, $i \in \{1,2,\ldots,|I|\}$, with $\gamma_i := \deg(\SL^{ls}_i(\delta))$. Note that 
$\SL^{rs}_i(\delta)$ is a single letter and all $\SL_i(\delta)$ end with different letters, due to~\cite[Lemma 6.12]{ET1}.

The latter was also used in~\cite[\S 4.25]{ET2} to derive~\eqref{eq:connect-sufficient} and hence the validity 
of Conjecture~\ref{conj:connectivity}, cf.~\cite[Proposition 4.28, Lemma 4.31]{ET2}.  
Recall that by~\cite[Lemma 6.13]{ET1}, $\chain(\alpha)\in \mathcal{I}$ iff $\alpha'$ contains $\alpha_\var$. 
For $\chain(\alpha)\in \mathcal{D}$, the key invariant $u_i(\alpha)$ from~\cite[\S 5.14]{ET2} equals 
$u_i(\alpha)=\alpha'$ by~\cite[Lemma 7.2]{ET2}. Finally, the irreducible chains $\chain(\beta_i)$ for 
special orders are given by $\beta_i=\deg(\SL^{ls}_i(\delta))$ and the key invariant $y_i$ from above 
equals $y_i=\SL(\beta_i)=\SL^{ls}_i(\delta)$, due to~\cite[Lemmas~7.3--7.4]{ET2}.


\section{New results}\label{sec:twice}

In this section, we present the proofs of above Conjectures~\ref{conj:imaginary}--\ref{conj:connectivity} and describe 
$\beta_i$ for the remaining classical types $B^{(1)}_n, C^{(1)}_n, D^{(1)}_n$ with the orders $<$ on $\wI$ such that 
the simple root $\alpha_\varepsilon$ appears exactly twice in $\delta$, where $\var\in \wI$ is the smallest letter.


\subsection{Left-to-Right algorithm}\label{ssec:left-to-right}
\

Henceforth, given elements $\alpha = a_0 \alpha_0 + a_1\alpha_1 + \cdots + a_{n}\alpha_{n}$ and 
$\beta = b_0\alpha_0 + b_1\alpha_1 + \cdots + b_{n}\alpha_{n}$ of the affine root lattice $\wQ$, 
we shall write $\alpha \subset \beta$ if $a_{i} \leq b_i$ for all~$i$.
We start with the following simple generalization of the ``Left-to-Right Algorithm'' from~\cite[\S4]{AT}, 
which constructs $\SL(\alpha)$ for $\alpha\in \wDelta^{+,\re}$ containing only one copy of~$\alpha_\var$.

\begin{lemma}[Left-to-Right Algorithm]\label{lemma:smallest.once.algo}
For $\alpha \in \wDelta^{+,\re}$ containing $\alpha_\varepsilon$ only once, consider the sequence of words 
$\{\ell_k\}_{k=1}^{|\alpha|}$ defined via $\ell_1 = \varepsilon$ and then recursively 
\begin{gather*}
  \ell_{i} = \ell_{i-1}a \quad \mathrm{with} \quad 
  a = \max \big\{ a\in \wI \colon [\sb[\ell_{i-1}],\sb[a]] \neq 0,\, \deg(\ell_{i-1}) + \alpha_a \subset \alpha \big\} 
\end{gather*}
for $i>1$. Then $\ell_{|\alpha|} = \SL(\alpha)$.
\end{lemma}

\begin{proof}
We prove this by induction on $|\alpha|$. The base case $|\alpha|=1$ is trivial. Suppose now the result holds for roots 
of height $<|\alpha|$. By the inductive hypothesis, $\ell_{|\alpha|-1} = \SL(\deg(\ell_{|\alpha|-1}))$, hence 
$\SL(\alpha) \geq \ell_{|\alpha|}$ by the Leclerc algorithm of Proposition~\ref{prop:generalized.Leclerc.algo}. 
Assume that $\SL(\alpha) > \ell_{|\alpha|}$, and let $w$ be their longest common prefix, $x$ be the next letter after $w$ 
in $\SL(\alpha)$, and $y$ be the next letter after $w$ in $\ell_{|\alpha|}$, so that $x > y$. However, as $wx$ is 
a standard Lyndon word (Lyndon since it starts with the only smallest letter $\var$), with $(wx)^{rs} = x$, 
we have $[\sb[\ell_{|w|}],\sb[x]] \neq 0$ and $\deg(\ell_{|w|}) + \alpha_x \subset \alpha$ 
by Proposition~\ref{prop:general.bracketing}. This implies $y \geq x$, a contradiction.
\end{proof}

We also record the following simple consequence of the convexity property:

\begin{lemma}\label{lemma:subset.imp.le}
If $\alpha \subsetneq \beta$ contain the same number of $\alpha_{\var}$ and $|\beta|<|\delta|$, 
then $\alpha < \beta$. 
\end{lemma}

\begin{proof}
Let us decompose $\beta-\alpha$ into a sum of simple roots $\beta-\alpha=\alpha_{i_1}+\ldots+\alpha_{i_N}$. By standard 
arguments as in the proof of~\cite[Lemma 4.9]{ET2} (while using that all encountered roots are real by $|\beta|<|\delta|$), 
there is a permutation $\sigma\in S_N$ such that $\eta_r:=\alpha+\alpha_{i_{\sigma(1)}}+\dots+\alpha_{i_{\sigma(r)}}$ are 
in $\wDelta^{+,\re}$ for all $0\leq r\leq N$. Applying iteratively convexity $\eta_r<\eta_{r+1}<\alpha_{i_{\sigma(r+1)}}$ 
of Theorem~\ref{thm:convexity}, we obtain $\alpha=\eta_0<\eta_N=\beta$.
\end{proof}


\subsection{Proof of Conjecture~\ref{conj:connectivity}}\label{ssec:Conj2-proof}
\

For a word $v$, let $\bv$ denote the word obtained from $v$ by removing its last letter. 
We start with the following simple result about standard factorization of $\SL_i(\delta)$:

\begin{lemma}\label{lemma:leclerc.im}
For any $1 \leq i \leq |I|$, the word $v=\overline{\SL^{rs}_i(\delta)}$ is a (possibly empty) prefix 
of $\SL^{ls}_i(\delta)$ and $v \neq \SL^{ls}_i(\delta)$. 
\end{lemma}

\begin{proof}
According to Lemma~\ref{lemma:leclerc.14}, we have $\SL_i(\delta) = (\SL^{ls}_i(\delta))^{k+1} f x$ for some $k\geq 0$, where 
$f$ is a possibly empty prefix of $\SL^{ls}_i(\delta)$. Thus, it suffices to show that $k=0$, so that $v=f$. We claim that $fx$ 
is an SL-word: this is clear when $f$ is empty, and otherwise follows from $fx$ starting with its only smallest letter $\var$. 
Therefore, we have $(k+1)\deg(\SL^{ls}_i(\delta)) = \delta - \deg(fx)\in \wDelta^{+,\re}$, which implies that $k=0$.
\end{proof}

Recall the set 
  $$ W_\delta= \big\{(\SL(\alpha),\SL(\delta - \alpha)) \colon |\alpha| < |\delta|, \SL(\alpha) < \SL(\delta - \alpha)\big\} $$ 
from \cite[Definition 4.4(b)]{ET1}. We call $(u,v)\in W_\delta$ \textbf{unstable pair} if $|v|>1$ and $\bv < u$. Note that 
$\bv < u < v$ implies that $\bv$ is actually a prefix of $u$. Moreover, the equality $\bv=u$ is not possible, due to 
$2\wDelta^{+,\re}\cap \wDelta^{+,\re}\ne \emptyset$.

According to Lemma~\ref{lemma:leclerc.im},  the suffix $\SL_i^{rs}(\delta)$ is of the form $\SL_i^{rs}(\delta)=fx$ where $f$ 
is a (possibly empty) prefix of $\SL_i^{ls}(\delta)$. Since $(\SL^{ls}_i(\delta), \SL^{rs}_i(\delta)) \in W_\delta$ for any 
$1\leq i\leq n$, we therefore conclude that it is either an unstable pair or $|\SL^{rs}_i(\delta)|=1$.

We will show in Proposition~\ref{prop:unstable.elements} below that the element of $W_\delta$ corresponding to the 
standard factorization of $\SL_1(\delta)$ is the unique unstable element, which implies:

\begin{corollary}\label{cor:rs-imaginary}
$|\SL_i^{rs}(\delta)| = 1$ for all $i > 1$.
\end{corollary}

On the other hand, $\SL_i^{r}(\delta)$ starts with the second occurrence of $\var$ in $\SL_i(\delta)$, due to~\cite[Lemma 3.1]{ET1}.
As $\SL_i(\delta)$ is Lyndon, it cannot end in $\var$, and so $|\SL_i^{r}(\delta)| > 1$ for all $i\geq 1$. 
Combining this with Corollary~\ref{cor:rs-imaginary}, we obtain~\eqref{eq:connect-sufficient}, which thus implies:

\begin{theorem}\label{thm:connectivity}
Conjecture~\ref{conj:connectivity} holds in the present setup (i.e.\ in types $B^{(1)}_n, C^{(1)}_n, D^{(1)}_n$ 
with $2\alpha_\var\subset \delta$ for the smallest letter $\var\in \wI$).
\end{theorem}


\subsection{Uniqueness result}\label{ssec:uniqueness}
\

Invoking $|\SL_1^{rs}(\delta)|=|\SL_1^{r}(\delta)|>1$ due to Remark~\ref{rem:SL1}, Lemma~\ref{lemma:leclerc.im} implies that 
the standard factorization of $\SL_1(\delta)$ yields an unstable pair $(\SL_1^{ls}(\delta),\SL_1^{rs}(\delta))\in W_{\delta}$. 
The following simple result will be needed below:

\begin{lemma}\label{lemma:Gamma.total.order}
For types $A_m,B_m,C_m$, define subsets $\Gamma_\bullet$ of their $\Delta^+$ as follows:
\begin{enumerate}[leftmargin=0.7cm]

\item[$\bullet$] 
for type $A_m$, set $\Gamma_1 := \{\alpha\in \Delta^+\colon \alpha_1 \subset \alpha\}$,

\item[$\bullet$] 
for type $B_m$, set $\Gamma_2 := \{\alpha\in \Delta^+\colon \alpha_1 \subset \alpha\}$, 

\item[$\bullet$] 
for type $C_m$, set $\Gamma_3 := \{\alpha\in \Delta^+\colon \alpha_m \subset \alpha, 2\alpha_{m-1}\nsubseteq \alpha\}$,  

\end{enumerate}
with the labeling of simple roots as in~\cite[\S4, Table Fin]{K}. 
Then $\subset$ gives a total order on each of these sets $\Gamma_\bullet$.
\end{lemma}

\begin{proof}
Straightforward check.    
\end{proof}

As a simple corollary, we note the following result:

\begin{corollary}\label{cor:subset.ordering}
Consider affine types $B_n^{(1)}$, $C_{n}^{(1)}$, $D_{n}^{(1)}$. Let $\alpha,\beta \in \wDelta^{+,\re}$~satisfy:    
\begin{enumerate}[leftmargin=0.7cm]

\item[$\bullet$] $|\alpha|,|\beta| < |\delta|$;

\item[$\bullet$] $\alpha_0 \subset \alpha,\beta$;

\item[$\bullet$] $2\alpha_i \not \subset \alpha$ and $2\alpha_i \not \subset \beta$ whenever $\alpha_i$ appears twice in $\delta$;

\item[$\bullet$] $\alpha_i \not\subset \alpha$ and $\alpha_i \not\subset \beta$ whenever $\alpha_i$ appears only once in $\delta$.

\end{enumerate}
Then either $\alpha \subseteq \beta$ or $\beta \subseteq \alpha$. 
\end{corollary}

\begin{figure}[ht]
\centering
    \begin{tikzpicture}[x=1.2cm, y=1.2cm]
        
        \begin{scope}[shift={(0,-2)}]
          \node[anchor=east] at (-1,0) {$B_n^{(1)}$};
          \node[dnode, label=left:{$\alpha_0$}]      (B0)  at (0,0.5)  {};
          \node[dnode, label=left:{$\alpha_1$}, fill=black]      (B1)  at (0,-0.5) {};
          \node[dnode, label=below:{$\alpha_2$}]     (B2)  at (1,0) {};
          \node[dnode, label=below:{$\alpha_3$}]     (B3)  at (2,0) {};
          \node[dnode, label=below:{$\alpha_{n-1}$}] (Bn1) at (4,0) {};
          \node[dnode, label=below:{$\alpha_n$}]     (Bn)  at (5,0) {};
          \draw (B0) -- (B2);
          \draw (B1) -- (B2);
          \draw (B2) -- (B3);
          \draw[chain] (B3) -- (Bn1);
          \dbondR{Bn1}{Bn}
        \end{scope}
        
        \begin{scope}[shift={(0,-3.8)}]
          \node[anchor=east] at (-1,0) {$C_n^{(1)}$};
          \node[dnode, label=below:{$\alpha_0$}]     (C0)  at (0,0) {};
          \node[dnode, label=below:{$\alpha_1$}]     (C1)  at (1,0) {};
          \node[dnode, label=below:{$\alpha_2$}]     (C2)  at (2,0) {};
          \node[dnode, label=below:{$\alpha_{n-1}$}] (Cn1) at (4,0) {};
          \node[dnode, label=below:{$\alpha_n$}, fill=black]     (Cn)  at (5,0) {};
          \dbondR{C0}{C1}
          \draw (C1) -- (C2);
          \draw[chain] (C2) -- (Cn1);
          \dbondL{Cn1}{Cn}
        \end{scope}
        
        \begin{scope}[shift={(0,-5.6)}]
          \node[anchor=east] at (-1,0) {$D_n^{(1)}$};
          \node[dnode, label=left:{$\alpha_0$}]      (D0)  at (0,0.5)  {};
          \node[dnode, label=left:{$\alpha_1$}, fill=black]      (D1)  at (0,-0.5) {};
          \node[dnode, label=below:{$\alpha_2$}]     (D2)  at (1,0) {};
          \node[dnode, label=below:{$\alpha_3$}]     (D3)  at (2,0) {};
          \node[dnode, label=below:{$\alpha_{n-2}$}] (Dn2) at (4,0) {};
          \node[dnode, label=right:{$\alpha_{n-1}$}, fill=black] (Dn1) at (5,0.5)  {};
          \node[dnode, label=right:{$\alpha_n$}, fill=black]     (Dn)  at (5,-0.5) {};
          \draw (D0) -- (D2);
          \draw (D1) -- (D2);
          \draw (D2) -- (D3);
          \draw[chain] (D3) -- (Dn2);
          \draw (Dn2) -- (Dn1);
          \draw (Dn2) -- (Dn);
        \end{scope}
        
    \end{tikzpicture}
    \caption{Dynkin Diagrams for types $B_n^{(1)}$, $C_{n}^{(1)}$, $D_{n}^{(1)}$.}
    \label{fig:dynkin.diagram}
\end{figure}
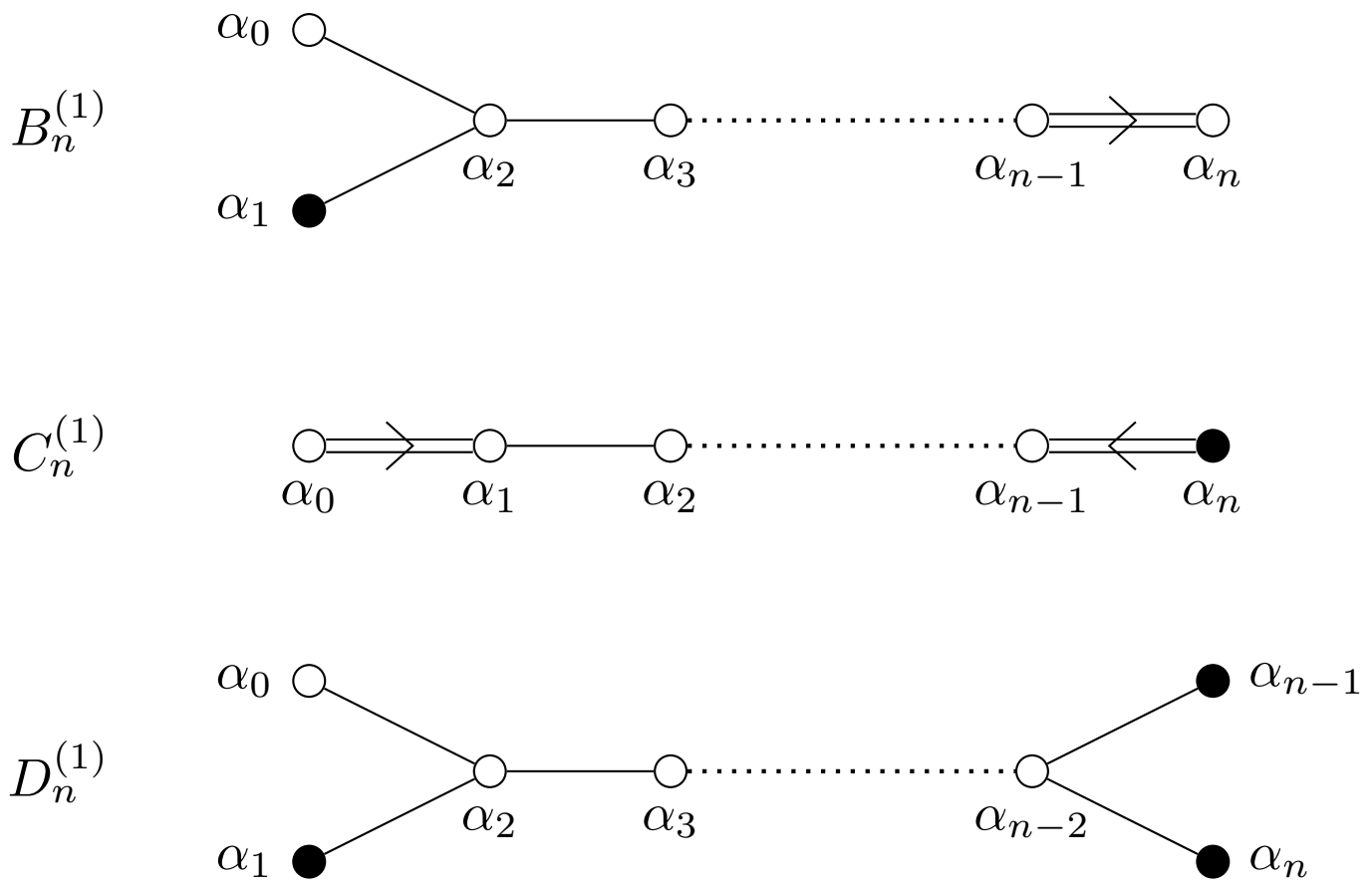

\begin{proof}
Consider the set $\Gamma\subset \wDelta^+$ consisting of $\gamma = \alpha_0 + p_1\alpha_1 + \dots + p_{n}\alpha_{n}$ with 
$p_i \leq 1$ whenever $\alpha_i$ occurs twice in $\delta$ and $p_i=0$ whenever $\alpha_i$ occurs once in $\delta$. We claim 
that the partial order $\subset$ gives a total order on $\Gamma$. To this end, consider the Dynkin diagram of our affine type 
with the nodes associated to roots $\alpha_i$ removed if $\alpha_i$ appears only once in $\delta$ and $i \neq 0$  
(such nodes are denoted bold in Figure~\ref{fig:dynkin.diagram}). 
In type $D_n^{(1)}$ this gives the type $A_{n-2}$ root system, in type $B_n^{(1)}$ this gives the type $B_{n}$ root system,  
and in type $C_{n}^{(1)}$ this gives type $C_{n}$ root system. These cases match with the three cases from 
Lemma~\ref{lemma:Gamma.total.order}, hence $\subset$ is indeed a total order on~$\Gamma$. 
\end{proof}

We are now ready to establish the uniqueness of unstable pairs:

\begin{proposition}\label{prop:unstable.elements}
In the above setup, $(\SL_1^{ls}(\delta),\SL_1^{rs}(\delta))$ is the only unstable pair.
\end{proposition}

\begin{proof}
Let $(u,v)\in W_\delta$ be an unstable element with $u=\SL(\alpha), v=\SL(\beta)$, and set 
$\hat\alpha:= \deg(\SL_1^{ls}(\delta))$, $\hat\beta := \deg(\SL_1^{rs}(\delta))$. Note that $\beta \nsubseteq \alpha$, 
due to Lemma~\ref{lemma:subset.imp.le}. Additionally, we note that any simple root $\alpha_j$ appears at most twice 
in $\delta$. Since $\bv$ is a prefix of $u$, the last letter $y$ of $v$ cannot be contained in $u$ (otherwise, either 
$\beta \subset \alpha$ or $3\alpha_y\subset \delta$). Thus, $\alpha_y$ is a simple root that appears only once in $\delta$ 
and due to symmetry of the root systems $B_n^{(1)}, C_n^{(1)}, D_n^{(1)}$ (as can be seen in Figure~\ref{fig:dynkin.diagram}),
we shall henceforth assume that $\alpha_y=\alpha_0$. Thus, $v$ ends in $0$ and $\beta$ is of the form 
$\beta=\alpha_0 + b_1\alpha_1 + \cdots + b_{n}\alpha_{n}$ with $b_i \leq 1$ and $b_j = 0$ whenever $\alpha_j \neq \alpha_0$ 
appears only once in $\delta$. Hence, $\alpha = a_1\alpha_1 + \cdots + a_{n}\alpha_{n}$ with all $a_i \geq 1$. 
The same arguments and conclusion apply to $\hat\alpha,\hat\beta$ as well.

Noting that $|\hat\alpha|,|\hat\beta|> 1$, we shall now consider two cases: 
\begin{enumerate}[leftmargin=*]
    
\item 
If $\alpha_0 \subsetneq \hat\beta$, then $\beta,\hat\beta$ satisfy conditions of Corollary~\ref{cor:subset.ordering}, 
hence $\hat\beta \subset \beta$ or $\beta \subset \hat\beta$. 

If $\hat \beta \subset \beta$, then as in the proof of Lemma~\ref{lemma:subset.imp.le}, we can write 
$\beta = \hat\beta + \alpha_{i_1} + \alpha_{i_2} + \dots + \alpha_{i_N}$, with each partial sum 
$\eta_r=\hat\beta + \alpha_{i_1} + \dots + \alpha_{i_r}$ being a real root and all $i_k\ne \var$. 
Thus, $\beta = \eta_{N-1} + \alpha_{i_N}$. Note that all chains $\{\chain(\alpha_{x})\}_{x\ne \var}$ are decreasing 
by monotonicity of Theorem~\ref{prop:monotonicity}, as $\SL(\delta+\alpha_x)$ starts with $\var<x$. We also have 
$\chain(\hat\beta)\in \mathcal{D}$, since $\SL_1(\delta)<\SL(\hat\beta)$. This yields by induction in $r$ that all 
$\chain(\eta_{r})\in \mathcal{D}$, due to Lemma~\ref{lem:monotonicity-additive}. Since $\SL(\eta_{N-1})$ starts with 
$\var < i_N$, we obtain $\eta_{N-1} < \beta < \alpha_{i_N}$ by convexity of Theorem~\ref{thm:convexity}. Therefore, 
we have $v^{ls} = \SL^{ls}(\beta) \geq \SL(\eta_{N-1})$, in accordance with~\cite[Lemma 5.9]{ET1}. As $\alpha+\beta=\delta$,
$m_1(\alpha)=m_1(\beta)$, and $\alpha<\beta$, we have $\chain(\alpha) \in \mathcal{I}$ and $\chain(\beta) \in \mathcal{D}$ 
by~\eqref{eq:monot-duality} and monotonicity of Theorem~\ref{prop:monotonicity}. Combining $\chain(\alpha) \in \mathcal{I}$, 
$\chain(\eta_{N-1})\in \mathcal{D}$, and $\alpha+\eta_{N-1}=\delta-\alpha_{i_N}\in \wDelta^{+,\re}$, we obtain $\alpha < \eta_{N-1}$ 
by Corollary~\ref{cor:pref-suff}(b). Thus $u=\SL(\alpha)<\SL(\eta_{N-1})\leq v^{ls}\leq \bv$, a contradiction with $(u,v)$ being unstable. 

If $\beta\subset \hat\beta$, then reversing the roles of $(\alpha,\beta)$ and $(\hat\alpha,\hat\beta)$ in the above arguments 
(while using $\chain(\beta) \in \mathcal{D}$ established above), we obtain that $(\SL_1^{ls}(\delta),\SL_1^{rs}(\delta))$ is 
not unstable, a contradiction. 

\item 
If $\alpha_0 \subsetneq \hat\alpha$, then we consider two cases depending on the order of $\hat\alpha \neq \beta$. 

First, assume that $\hat\alpha < \beta$. To this end, we first note that $\alpha<\hat\alpha$ as:
\begin{enumerate}[leftmargin=*]

\item[$\bullet$]
$\alpha \leq m_1(\alpha)$ due to $\chain(\alpha)\in \mathcal{I}$ and monotonicity of Theorem~\ref{prop:monotonicity}, 

\item[$\bullet$]
$m_1(\alpha) \leq (\delta,2)$ as $\spanset^1_1$ is $1$-dimensional and spanned by $h_{\hat\alpha}t$ 
and $\alpha\notin \chain(\hat\alpha)$; 

\item[$\bullet$]
$(\delta,2) < \hat\alpha=\SL^{ls}_1(\delta)$ due to Lemma~\ref{lem:imaginary-properties}(b).

\end{enumerate}
As $\bv$ is a prefix of $\SL(\alpha)$ and $\SL(\alpha)<\SL(\hat\alpha)<\SL(\beta)=\bv 0$, we see that $\bv$ is a prefix 
of $\SL(\hat\alpha)$. Combining this with $\alpha_0 \subset \hat\alpha$, we obtain $\beta \subset \hat\alpha$. Since both 
$\beta,\hat\alpha$ contain $\alpha_\var$ only once, we conclude that $\beta < \hat\alpha$ by Lemma~\ref{lemma:subset.imp.le}, 
a contradiction. 

Let us now assume that $\hat\alpha > \beta$. Let $\ell$ be the longest common prefix of $\SL(\hat\alpha)=\SL_1^{ls}(\delta)$ 
and $\SL(\beta)=v$, with $x$ being the next letter after it in $\SL_1^{ls}(\delta)$. If $\ell = v$, then we get a contradiction 
with Corollary~\ref{cor:pref-suff}(c), as $\chain(\hat\alpha) \in \mathcal{I}$ and $\chain(\beta) \in \mathcal{D}$. 
Thus $|\ell| < |v|$, and so $\ell$ is a prefix of $\bv$. As $\hat\alpha > \beta$, then $\deg(\ell) + \alpha_x \not\subset \beta$ 
by Lemma~\ref{lemma:subset.imp.le}, so that $\alpha_x\subset \alpha$. Since $\deg(\ell) \subseteq \deg(\bar{v})\subset \alpha$, 
we then obtain $\deg(\ell) + \alpha_x \subset \alpha$. The latter implies $u \geq \SL(\deg(\ell)+\alpha_x)=\ell x$ 
by Lemma~\ref{lemma:subset.imp.le}. Combining this with $v>u$, we get $v>\ell x$, a contradiction.

\end{enumerate}

Thus, $(\SL_1^{ls}(\delta),\SL_1^{rs}(\delta))$ is indeed the only unstable pair in $W_\delta$.
\end{proof}


\subsection{Atoms and $\var$-arcs}\label{ssec:atoms}
\

Consider the set $\Atom\subset \wI^*$ of \textbf{atoms}: words starting with $\var$ and containing no other $\var$ 
(all atoms are clearly Lyndon words). Any $\ell'\in \wI^*$ starting with $\var$ admits a unique \textbf{atom decomposition} 
$\ell'=\ell'_1 \ell'_2 \dots \ell'_{K'}$  with $\ell'_j\in \Atom$. Let $\preceq$ denote the order on $\Atom$, inducing 
a lexicographical order on $\Atom^*$. Presenting words in $\wI^*$ as concatenation of atoms preserves the lexicographic order 
($\ell'_1 \ell'_2 \dots \ell'_{K'} \preceq \ell''_1 \ell''_2 \dots \ell''_{K''}$ in $\Atom^*$ iff 
$\ell'_1 \ell'_2 \dots \ell'_{K'} \leq \ell''_1 \ell''_2 \dots \ell''_{K''}$ in $\wI^*$) and hence the property of being Lyndon. 
Moreover, the costandard factorization of such words $\ell'=\ell'_1 \ell'_2 \dots \ell'_{K'}\ (K'>1)$ in $\wI^*$ refines their 
costandard factorization in $\Atom^*$: $(\ell')^l=\ell'_1 \dots \ell'_a$ for some $1\leq a<K'$.

The set of $\wQ$-degrees of standard atoms shall be called \textbf{(generalized) $\var$-arcs}. 
This terminology is due to their explicit description: 
\begin{enumerate}[leftmargin=0.7cm]

\item[$\bullet$]
For type $C^{(1)}_n$, these are all non-full arcs on the ``complete circle'' 
\[
   0 \leftrightarrow 1^- \leftrightarrow \dots \leftrightarrow (n-1)^- \leftrightarrow n\leftrightarrow (n-1)^+ 
     \leftrightarrow \dots \leftrightarrow 1^+ \leftrightarrow 0 
\]
which contain only single $\var$, and are identified up to a $\BZ_2$-symmetry $k^\pm \leftrightarrow k^\mp$.

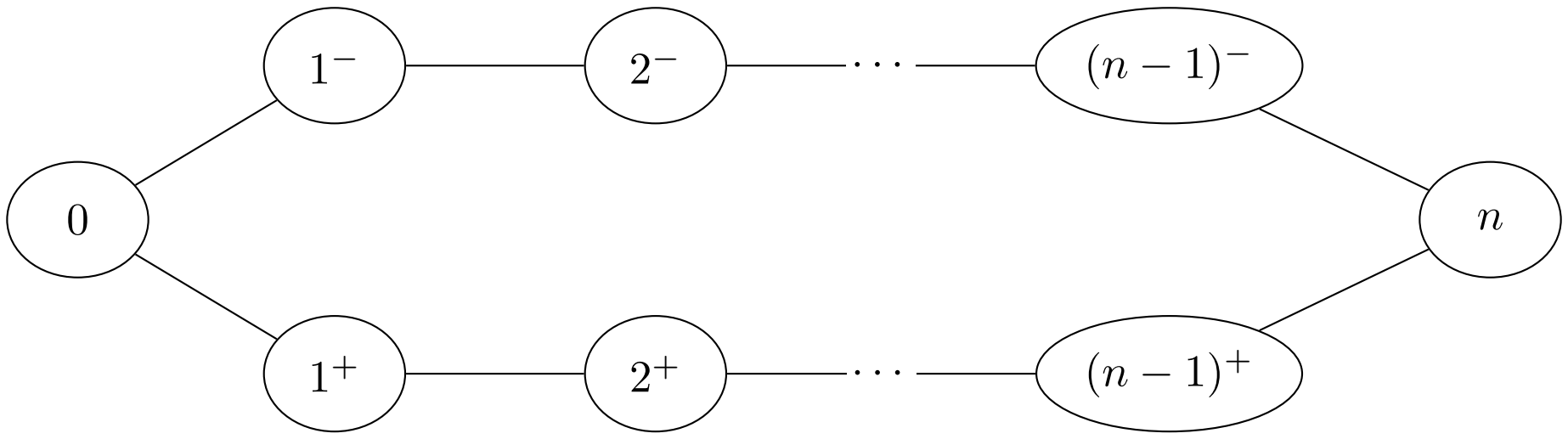
\begin{figure}[ht]
    \centering
    \begin{tikzpicture}     
      \node[v] (0)  at (0,0)    {$0$};
      \node[v] (1m) at (2,1.2)  {$1^-$};
      \node[v] (2m) at (4.5,1.2){$2^-$};
      \node[big] (nm) at (8.5,1.2) {$(n-1)^-$};
      \node[v] (n)  at (11,0)   {$n$};
      \node[v] (1p) at (2,-1.2) {$1^+$};
      \node[v] (2p) at (4.5,-1.2){$2^+$};
      \node[big] (np) at (8.5,-1.2) {$(n-1)^+$};
     
      \draw (0) -- (1m);
      \draw (0) -- (1p);
      \draw (1m) -- (2m);
      \draw (2m) -- node[midway, fill=white, inner sep=1pt] {$\cdots$} (nm);
      \draw (nm) -- (n);
      \draw (1p) -- (2p);
      \draw (2p) -- node[midway, fill=white, inner sep=1pt] {$\cdots$} (np);
      \draw (np) -- (n);
    \end{tikzpicture}
    \caption{$C_n^{(1)}$ complete circle.}
    \label{fig:C.n.complete.circle}
\end{figure}

\item[$\bullet$]
for type $B^{(1)}_n$, these are all non-full (generalized) arcs on the ``complete circle'' 
\[
  \{0,1\} \leftrightarrow 2^-\leftrightarrow \dots\leftrightarrow (n-1)^-\leftrightarrow n^-\leftrightarrow n^+
  \leftrightarrow (n-1)^+\leftrightarrow \dots \leftrightarrow 2^+\leftrightarrow \{0,1\}
\]
which contain only single $\var$, and are identified up to a $\BZ_2$-symmetry $k^\pm \leftrightarrow k^\mp$.
The meaning of $\{0,1\}$ is that both must be included if $2^-$ and $2^+$ are on the arc, while any subset 
of $\{0,1\}$ can be chosen if arc contains only $2^+$ or $2^-$.

\begin{figure}[ht]
    \centering
    \begin{tikzpicture}     
      \node[big] (01) at (0,0) {$\{0,1\}$};
      \node[v] (2m) at (2,1.2)  {$2^-$};
      \node[v] (3m) at (4,1.2)  {$3^-$};
      \node[big] (n1m) at (8,1.2) {$(n-1)^-$};
      \node[v] (nm) at (10.5,1.2) {$n^-$};
      \node[v] (2p) at (2,-1.2) {$2^+$};
      \node[v] (3p) at (4,-1.2) {$3^+$};
      \node[big] (n1p) at (8,-1.2) {$(n-1)^+$};
      \node[v] (np) at (10.5,-1.2) {$n^+$};
     
      \draw (01) -- (2m);
      \draw (01) -- (2p);
      \draw (2m) -- (3m);
      \draw (3m) -- node[midway, fill=white, inner sep=1pt] {$\cdots$} (n1m);
      \draw (n1m) -- (nm);
      \draw (2p) -- (3p);
      \draw (3p) -- node[midway, fill=white, inner sep=1pt] {$\cdots$} (n1p);
      \draw (n1p) -- (np);
      \draw (nm) -- (np);
    \end{tikzpicture}
    \caption{$B_n^{(1)}$ complete circle.}
    \label{fig:placeholder-1}
\end{figure}
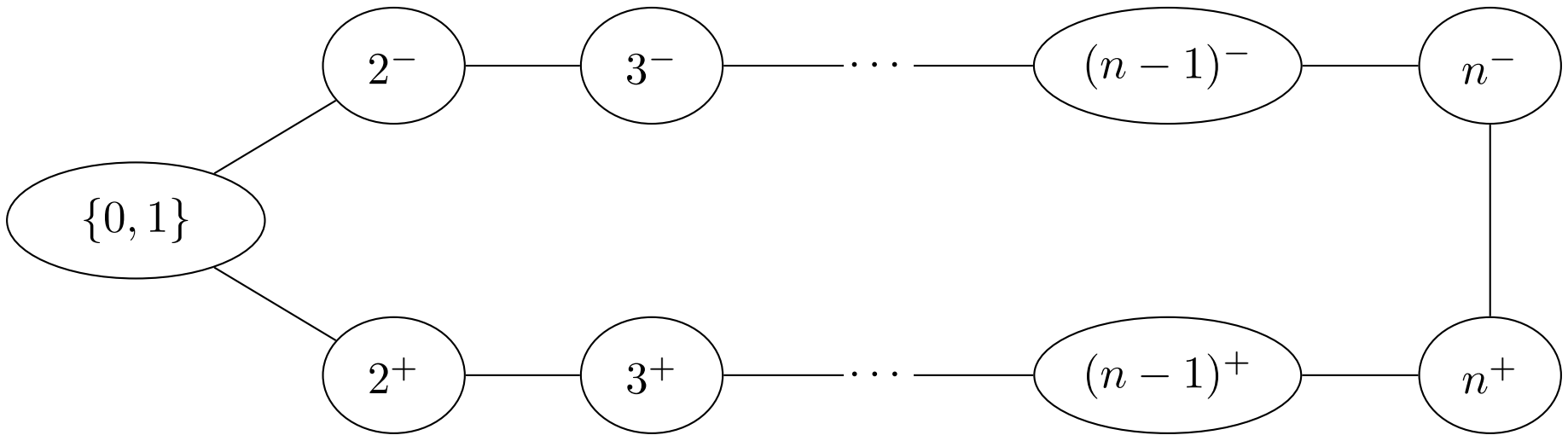

\item[$\bullet$]
for type $D^{(1)}_n$, these are all non-full (generalized) arcs on the ``complete circle'' 
\[
  \{0,1\}\leftrightarrow 2^-\leftrightarrow \dots\leftrightarrow (n-2)^-\leftrightarrow \{n-1,n\} \leftrightarrow (n-2)^+
  \leftrightarrow \dots \leftrightarrow 2^+\leftrightarrow \{0,1\}
\]
which contain only single $\var$, and are identified up to a $\BZ_2$-symmetry $k^\pm \leftrightarrow k^\mp$.
The meaning of $\{0,1\}$ is as in type $B^{(1)}_n$, and the meaning of $\{n-1,n\}$ is alike 
(using the natural $\BZ_2$-symmetry replacing $2^\pm$ rather by $(n-2)^\pm$).

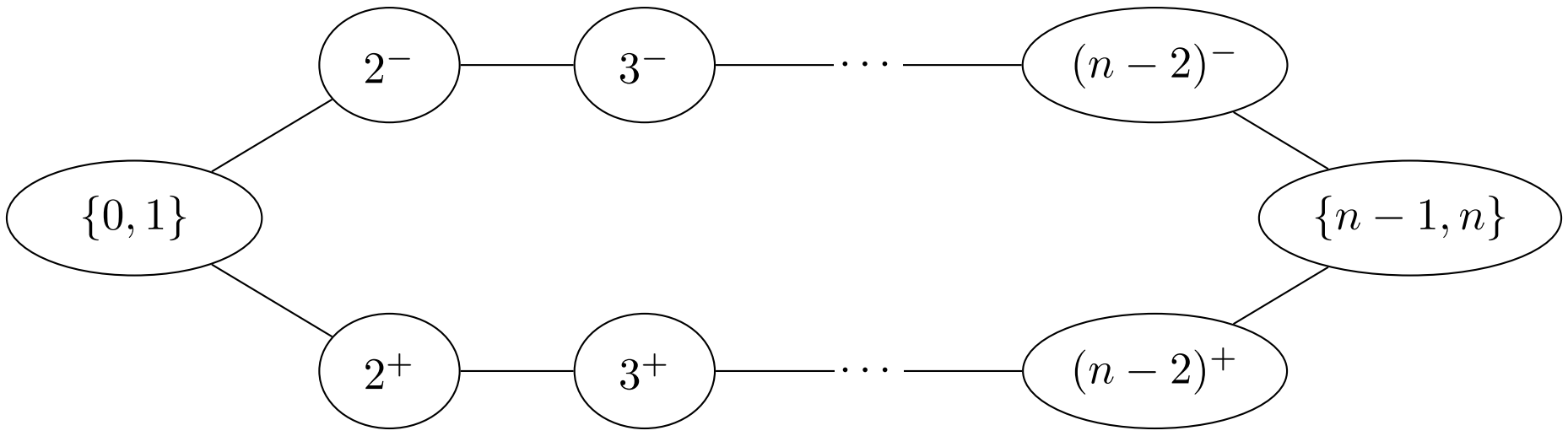
\begin{figure}[ht]
    \centering
    
    \begin{tikzpicture}     
      \node[big] (01) at (0,0) {$\{0,1\}$};
      \node[v] (2m) at (2,1.2)  {$2^-$};
      \node[v] (3m) at (4,1.2)  {$3^-$};
      \node[big] (n2m) at (8,1.2) {$(n-2)^-$};
      \node[v] (2p) at (2,-1.2) {$2^+$};
      \node[v] (3p) at (4,-1.2) {$3^+$};
      \node[big] (n2p) at (8,-1.2) {$(n-2)^+$};
      \node[big] (n1n) at (10,0) {$\{n-1,n\}$};
     
      \draw (01) -- (2m);
      \draw (01) -- (2p);
      \draw (2m) -- (3m);
      \draw (3m) -- node[midway, fill=white, inner sep=1pt] {$\cdots$} (n2m);
      \draw (n2m) -- (n1n);
      \draw (2p) -- (3p);
      \draw (3p) -- node[midway, fill=white, inner sep=1pt] {$\cdots$} (n2p);
      \draw (n2p) -- (n1n);
    \end{tikzpicture}
    \caption{$D_n^{(1)}$ complete circle.}
    \label{fig:placeholder-2}
\end{figure}

\end{enumerate}

The following properties follow immediately from the algorithm of Lemma~\ref{lemma:smallest.once.algo}:

\begin{lemma}\label{lem:arcs-properties}
(a) If two $\var$-arcs $\gamma_1<\gamma_2$ satisfy $\alpha_x\notin \gamma_1,\gamma_2$, and 
$\gamma_1+\alpha_x, \gamma_2+\alpha_x$ are both $\var$-arcs, then $\gamma_1+\alpha_x < \gamma_2+\alpha_x$.

\smallskip
\noindent
(b) If two $\var$-arcs $\gamma_1<\gamma_2$ satisfy $\alpha_x\in \gamma_1,\gamma_2$ but $2\alpha_x\notin \gamma_1,\gamma_2$, 
and $\gamma_1+\alpha_x, \gamma_2+\alpha_x$ are both $\var$-arcs, then $\gamma_1+\alpha_x < \gamma_2+\alpha_x$.

\smallskip
\noindent
(c) If two $\var$-arcs $\gamma_1\subset \gamma_2$ are such that $\gamma_1+\alpha_x$ and $\gamma_2+\alpha_x$ 
are also $\var$-arcs and $\SL(\gamma_2+\alpha_x)=\SL(\gamma_2)x$, then also $\SL(\gamma_1+\alpha_x)=\SL(\gamma_1)x$. 
\end{lemma}

\begin{proof}
Parts (a)--(b) are obvious in type $C$, as the conditions imply the $\var$-arc inclusion $\gamma_1\subset \gamma_2$, 
hence $\gamma_1+\alpha_x \subset \gamma_2+\alpha_x$ and so $\gamma_1+\alpha_x < \gamma_2+\alpha_x$ by Lemma~\ref{lemma:subset.imp.le}. 
The same argument also applies to types $B,D$ unless $\gamma_1,\gamma_2$ both have other end-point being two different elements 
of the same multiset $\{0,1\}$ or $\{n-1,n\}$, in which case the claim still easily follows from the algorithm of 
Lemma~\ref{lemma:smallest.once.algo}, see Remark~\ref{rem:aux}.

For part (c), we note that while applying the algorithm of Lemma~\ref{lemma:smallest.once.algo} we essentially have two choices on each step:
extending the $\var$-arc either one step to the left or to the right (note that in case of getting to a multiset $\{0,1\}$ or $\{n-1,n\}$, 
we necessarily pick the maximal element first, but then in next steps we can not extend any further until we also get the second element of 
the same multiset). With this perspective in mind, given that $\SL(\gamma_2+\alpha_x)$ ends in end-point letter $x$, we must have exhausted 
the other direction before finally getting to $x$. Hence, the same will occur to $\SL(\gamma_1+\alpha_x)$ which must therefore also end in $x$.
\end{proof}

\begin{remark}\label{rem:aux}
Let us present a more direct argument for parts (a)--(b), which applies in somewhat wider generality. Let $y$ be the common end-point 
of $\var$-arcs representing $\gamma_1,\gamma_2$ that is adjacent to the added $x$. If $y$ does not occur in the 
common prefix of $\SL(\gamma_1),\SL(\gamma_2)$, then it means that when constructing $\SL(\gamma_1+\alpha_x), \SL(\gamma_2+\alpha_x)$ 
one letter at a time using Lemma~\ref{lemma:smallest.once.algo}, the first different letters will occur in the same spot as when comparing 
$\SL(\gamma_1), \SL(\gamma_2)$, so that $\SL(\gamma_1+\alpha_x) < \SL(\gamma_2+\alpha_x)$. Let us next assume that the common prefix of 
$\SL(\gamma_1),\SL(\gamma_2)$ does contain $y$. Then each step after it, we are comparing letters $s_i,t_i$ in the remaining parts of 
$\gamma_1,\gamma_2$, while when comparing $\SL(\gamma_1+\alpha_x),\SL(\gamma_2+\alpha_x)$ we shall be comparing 
$\max\{x,s_i\}, \max\{x,t_i\}$. If $s_i=t_i$, then $\max\{x,s_i\}=\max\{x,t_i\}$ and so we either pick $x$ for both, or the same letters 
as in $\SL(\gamma_1),\SL(\gamma_2)$. If $s_i\ne t_i$, then $s_i<t_i$. If $x$ was already picked for both words before, then we are done. 
Otherwise, we consider three cases:
\begin{enumerate}[leftmargin=0.7cm]

\item[$\bullet$]
if $s_i<t_i<x$, then we pick $x$ for both $\SL(\gamma_1+\alpha_x), \SL(\gamma_2+\alpha_x)$ and then still compare $s_i,t_i$ 
on the next step, so that $\SL(\gamma_1+\alpha_x) < \SL(\gamma_2+\alpha_x)$,

\item[$\bullet$]
if $x<s_i<t_i$, then we pick respectively $s_i,t_i$, hence $\SL(\gamma_1+\alpha_x) < \SL(\gamma_2+\alpha_x)$,

\item[$\bullet$]
if $s_i<x<t_i$, then we pick $x$ for $\SL(\gamma_1+\alpha_x)$ and $t_i$ for $\SL(\gamma_2+\alpha_x)$, so that 
$\SL(\gamma_1+\alpha_x) < \SL(\gamma_2+\alpha_x)$.

\end{enumerate}    
\end{remark}


\subsection{Imaginary words}\label{ssec:Conj1-proof}
\

For any $i>1$, $\SL^{rs}_i(\delta)$ is a single letter $x$ by Corollary~\ref{cor:rs-imaginary}, so that 
$\SL^{ls}_i(\delta)=\SL(\delta-\alpha_x)$. Meanwhile, the costandard factorization $\SL_i(\delta)=uv$ is the atom 
decomposition, so that both $u=\SL^{l}_i(\delta)$ and $v=\SL^{r}_i(\delta)$ start with $\var$, and have no other copies 
of $\var$. Writing $v=\bv x$, we see that $\bv$ is a standard Lyndon word (Lyndon as it starts with the smallest letter, 
and standard as a subword of a standard word), so that $\deg(\bv)\in \wDelta^{+,\re}$. 
Let $w=\SL(\delta-\deg(\bv))=\SL(\deg(u)+\alpha_x)$.

\begin{theorem}\label{thm:two-delta}
We have $\SL_i(2\delta)=\SL^{ls}_i(\delta) w\bv x=u \bv w \bv x$.    
\end{theorem}

\begin{proof}
First, we claim that $\fm=u \bv w \bv x$ is Lyndon. Indeed, $\bv>u$ as $(u,v)$ is not unstable by 
Proposition~\ref{prop:unstable.elements}. Also, as $\deg(w)=\deg(u)+\alpha_x$ and $u<x$ (since $u$ starts with $\var$), 
we get $u<w<x$ by the convexity of Theorem~\ref{thm:convexity}. Therefore, atom $u$ is smaller than other constituent 
atoms $\bv$, $w$, and $v=\bv x$. Hence $\fm \in \LL$.

Next, we show that its bracketing is not in $\spanset^{2}_{i-1}$. 
Note that $h_{v} t, h_x t \in \spanset^1_{i}\backslash \spanset^1_{i-1}$ by Proposition~\ref{prop:general.bracketing}. 
Invoking the flag periodicity of Proposition~\ref{prop:spanset.equiv}, we thus get 
$h_{v} t^2, h_x t^2 \in \spanset^2_{i}\backslash \spanset^2_{i-1}$. As the suffix in the costandard factorization of 
above $\fm$ is either of $v=\bv x$, $w\bv x$ or $\bv w \bv x$,  and $\deg(w)+\deg(\bv)=\delta$, we obtain 
$\sb[\fm]\in \spanset^2_{i}\backslash \spanset^2_{i-1}$.

Finally, let us prove that $\SL_i(2\delta)\leq u \bv w \bv x$. According to Lemma~\ref{lem:imaginary-properties}(d), 
the standard prefix $\SL^{ls}_i(2\delta)$ and hence $\SL_i(2\delta)$ starts with $\SL^{ls}_i(\delta)$. We claim that 
$u$ and $\bv$ are actually the first two atoms of $\SL^{ls}_i(2\delta)$. Indeed, if $y\ne \var$ is the letter after 
$\SL^{ls}_i(\delta)$ in $\SL_i(2\delta)$, then $u<\bv<\bv y$ and $u,\bv y$ are Lyndon, hence $u\bv y$ is standard Lyndon. 
However, $\deg(u\bv y)=\delta-\alpha_x+\alpha_y$, which is an affine root iff $y=x$, but the latter contradicts to 
Corollary~\ref{cor:pref-suff}(d). This shows that the atom decomposition of $\SL_i(2\delta)$ is 
$\SL_i(2\delta)=u \bv \ell \ell'$ with $\ell,\ell'\in \Atom$. It thus remains to prove that $\ell\leq w$.

Assuming the contradiction to the latter, let $\ell>w$. Invoking $\bv,w>u$ from above, we conclude that $u \bv \ell$ is 
standard Lyndon of degree $\deg(u \bv \ell)=\delta + \deg(\ell) - \alpha_x$. Thus $\gamma=\deg(\ell) - \alpha_x \in \wDelta^{+,\re}$, 
and we set $\tilde{\ell}=\SL(\gamma)$. Note that $\chain(\deg(u \bv \ell))\in \mathcal{I}$ by Corollary~\ref{cor:pref-suff}(d). 
As $\SL_i(2\delta)=(u\bv\ell)(\ell')$ we also have $m_1(u\bv\ell)=(\delta,i)$ by Proposition~\ref{prop:spanset.equiv}(b) 
and Corollary~\ref{cor:mk.im.factor}(a). Thus $\chain(\gamma)\in \mathcal{I}$, $m_1(\gamma)=(\delta,i)$, $|\gamma|<|\delta|$, 
so that $\tilde{\ell}=\SL(\gamma)\leq u\bv$. As $\tilde\ell$ is a single atom, we therefore obtain $\tilde\ell \leq u$, so that 
\begin{equation}\label{eq:gamma-vs-u}
  \gamma \leq \deg(u).    
\end{equation}
Invoking $\deg(\ell)-\deg(\tilde\ell)=\alpha_x=\deg(w)-\deg(u)$, we shall now prove that $\ell\leq w$. 
We consider four cases:

\begin{enumerate}[leftmargin=0.7cm]

\item 
If $\alpha_x\notin \gamma,\deg(u)$, then~\eqref{eq:gamma-vs-u} implies $\gamma+\alpha_x \leq \deg(u)+\alpha_x$ 
by Lemma~\ref{lem:arcs-properties}(a), so that $\ell\leq w$. 

\item
If $\alpha_x\in \gamma,\deg(u)$ but $2\alpha_x\notin \gamma,\deg(u)$, then~\eqref{eq:gamma-vs-u} implies 
$\gamma+\alpha_x \leq \deg(u)+\alpha_x$ by Lemma~\ref{lem:arcs-properties}(b), so that $\ell\leq w$ . 

\item
Consider now the case when $\alpha_x\in \deg(u)$, $2\alpha_x\notin \deg(u)$, $\alpha_x\notin\gamma$. 
If $\gamma\subset \deg(u)$, then $\ell\leq w$ by Lemma~\ref{lemma:subset.imp.le}. We shall henceforth assume that 
$\gamma \nsubseteq \deg(u)$. Note that $\gamma \leq \deg(u)<\deg(\bv)$ and $\alpha_x\notin \gamma,\deg(\bv)$, so that  
$\gamma\subset \deg(\bv)$ (the only exceptions that may occur are in types $B,D$ when $\gamma,\deg(\bv)$ end 
in two different elements of the multiset $\{1,2\}$ or $\{n-1,n\}$, but then we would have 
$\gamma\subset \deg(u)$, a contradiction).   
As $v=\bv x$ ends in letter $x$, we also have $\ell=\tilde{\ell}x$ by Lemma~\ref{lem:arcs-properties}(c). 
Since $\tilde\ell\leq u$ and $\tilde\ell$ is not a prefix of $u$ (because $\gamma \notin \deg(u)$), 
we obtain $\ell=\tilde{\ell}x<u<ux\leq w$, with the last inequality due to Proposition~\ref{prop:generalized.Leclerc.algo}.

\item
Finally, if $\alpha_x\in \gamma$, $2\alpha_x\notin \gamma$, $\alpha_x\notin \deg(u)$, then we claim that again $\ell\leq w$. 
Indeed, combining \eqref{eq:gamma-vs-u} with aforementioned $u<w$, we get $\SL(\gamma)<w$. Let $m$ denote the longest common 
prefix of $\SL(\gamma)$ and $w$. Invoking the algorithm of Lemma~\ref{lemma:smallest.once.algo}, it is clear that the length 
$|m|+1$ prefixes of $\SL(\gamma),\SL(\gamma+\alpha_x)$ are the same, hence $\ell=\SL(\gamma+\alpha_x)<w$, as claimed.

\end{enumerate}
This completes the proof.
\end{proof}

This theorem establishes the $k=2$ case of Conjecture~\ref{conj:imaginary} with $w'=w\bv$. 
Due to~\cite[Remark 6.28, Proposition 6.31]{ET1}, it thus implies the validity of Conjecture~\ref{conj:imaginary}:

\begin{theorem}
Conjecture~\ref{conj:imaginary} holds in the present setup (i.e.\ in types $B^{(1)}_n$, $C^{(1)}_n$, $D^{(1)}_n$ with 
$2\alpha_\var\subset \delta$ for the smallest letter $\var\in \wI$). Explicitly, for all $k\geq 2$ we have:
\begin{equation}\label{eq:conjectured prefactor}
\begin{split}
  & \SL_i(k\delta)=\SL^{ls}_i(k\delta)x, \\
  & \SL^{ls}_i(k\delta) = \SL^{ls}_i(\delta) (w\bv)^{k-1} = u \bv (w \bv)^{k-1} = u (\bv w)^{k-1} \bv. 
\end{split}
\end{equation}  
Moreover, $w\bv$ is a cyclic permutation of some $\SL_j(\delta)$ with $j\leq i$.
\end{theorem}

\begin{remark}
According to Proposition~\ref{prop:y.i} below, the index $j$ above is such that
\[
 (\delta,j)=M_1(\beta_i)=
 \begin{cases}
   M_1(\deg(\SL^{ls}_i(\delta))) &  \text{if}\ w<\bv \\
   M_1(\deg(\SL^{l}_i(\delta)))  &  \text{if}\ w>\bv
 \end{cases}.
\]
\end{remark}


\subsection{Irreducible chains}\label{ssec:beta}
\

In the context and notations of the above theorem and the fact that each $\SL_\bullet(\delta)$ consists of two atoms, 
we note two possibilities for the corresponding $\SL_j(\delta)$:
\begin{itemize}[leftmargin=0.7cm]

\item[(A)] if $w<\bv$, then $\SL_j(\delta) = w\bv$,

\item[(B)] if $\bv<w$, then $\SL_j(\delta) = \bv w$.

\end{itemize}
This allows to describe $\beta_i$ from Proposition~\ref{prop:irr.chains} in terms of standard/costandard factorization 
of $\SL_i(\delta)$. To do so, we recall the words $y_i$ from Section~\ref{ssec:ET2-results}.

\begin{proposition}\label{prop:y.i}
(a) If $w<\bv$, then $y_i=\SL^{ls}_i(\delta)$ and $\beta_i=\deg(\SL^{ls}_i(\delta))$.    

\smallskip
\noindent
(b) If $w>\bv$, then $y_i=\SL^{ls}_i(\delta)w=\SL^l_i(\delta)\SL(M_1(\beta_i))$ and $\beta_i=\deg(\SL^{l}_i(\delta))$.    
\end{proposition}

\begin{proof}
According to Proposition~\ref{prop:y-properties}(b), the word $y_i$ has the following structure:
\[
  y_i=\SL^{ls}_i(\delta) v_1\dots v_{N-1}, \qquad v_1\geq \dots \geq v_{N-1}>\SL_\jmath(\delta), 
\]
whereas $M_1(\beta_i)=(\delta,\jmath)$. Choose the smallest $k>0$ such that $|y_i|<k|\delta|$. 
According to Lemma~\ref{lem:y-vs-imaginary}, for some (possibly empty) prefix $\tilde{w}$ of $\SL_\jmath(\delta)$, we have 
\[
  \SL^{ls}(k'\delta) = y_i (\SL_\jmath(\delta))^{k'-k}\tilde{w} 
  = \SL^{ls}_i(\delta) v_1\dots v_{N-1} (\SL_\jmath(\delta))^{k'-k}\tilde{w} 
  \qquad \forall\, k'\geq k. 
\]
Let $\tilde{w}=\tilde{w}_1\dots \tilde{w}_M$ be the canonical factorization of $\tilde{w}$. Then 
\begin{equation}\label{eq:canonical comparison}
  v_1 \geq \dots\geq v_{N-1} > \SL_\jmath(\delta) > \tilde{w}_1\geq \dots \geq \tilde{w}_M
\end{equation}
Combining this with~\eqref{eq:conjectured prefactor}, we shall now consider the corresponding two cases:
\begin{itemize}[leftmargin=*]

\item[(A)] 
if $w<\bv$, then $w \bv=\SL_j(\delta)$ so that 
\[
  v_1\dots v_{N-1} (\SL_\jmath(\delta))^{k'-k} \tilde{w}_1 \dots \tilde{w}_M=(w\bv)^{k'-1}=(\SL_j(\delta))^{k'-1}.
\]
Combining~\eqref{eq:canonical comparison} with the uniqueness of the canonical factorization, we therefore obtain 
$v_\bullet=\emptyset$ so that $y_i=\SL^{ls}_i(\delta)$ as claimed, $k=1$, $\tilde{w}=\emptyset$, and $\jmath=j$;  

\item[(B)] 
if $\bv<w$, then $\bv w=\SL_j(\delta)$ and $w>\SL_j(\delta)>\bv$, so that 
\[
  v_1\dots v_{N-1} (\SL_\jmath(\delta))^{k'-k} \tilde{w}_1 \dots \tilde{w}_M 
  = (w\bv)^{k'-1} = w (\bv w)^{k'-2} \bv = w (\SL_j(\delta))^{k'-2} \bv. 
\]  
By uniqueness of the canonical factorization, we therefore obtain $\tilde{w}=\bv$, $v_1\dots v_{N-1}=v_1=w$, $\jmath=j$, 
so that $y_i=\SL^{ls}_i(\delta)w=\SL^l_i(\delta)\bv w = \SL^l_i(\delta)\SL_j(\delta)$.

\end{itemize}
As $\deg(y_i)\in \chain(\beta_i)$ by Proposition~\ref{prop:y-properties}(a), we get the claimed formulas for $\beta_i$.
\end{proof}


\end{document}